\documentclass[11pt]{amsart}
\usepackage[T1]{fontenc}
\usepackage[utf8]{inputenc}
\usepackage{lmodern,microtype}
\usepackage[textwidth=500pt,textheight=680pt,centering]{geometry}
\usepackage{amsmath,amssymb,amsthm,mathtools}
\usepackage[foot]{amsaddr}
\usepackage[dvipsnames]{xcolor}
\usepackage[colorlinks=true,linkcolor=MidnightBlue,citecolor=MidnightBlue,urlcolor=MidnightBlue]{hyperref}
\usepackage{orcidlink}

\numberwithin{equation}{section}
\newtheorem{theorem}{Theorem}[section]
\newtheorem{proposition}[theorem]{Proposition}
\newtheorem{lemma}[theorem]{Lemma}
\newtheorem{corollary}[theorem]{Corollary}

\newtheoremstyle{remarkitalic}
  {.5\topsep}{.5\topsep} % espacio antes y después
  {\itshape}             % texto de la observación
  {}                     % sangría
  {\itshape}             % encabezado «Remark»
  {.}{.5em}{}
\theoremstyle{remarkitalic}
\newtheorem{remark}[theorem]{Remark}

\newcommand{\R}{\mathbb R}

\newcommand{\lap}[1]{(-\Delta|_{#1})}
\newcommand{\dd}{\,dx}
\newcommand{\ds}{\,d\sigma}
\newcommand{\norm}[1]{\left\lVert#1\right\rVert}
\newcommand{\ip}[2]{\left\langle#1,#2\right\rangle}
\DeclareMathOperator{\Tr}{Tr}
\DeclareMathOperator{\supp}{supp}
\DeclareMathOperator{\diver}{div}
\DeclareMathOperator{\dist}{dist}
\title[Pohozaev identity for the spectral fractional Laplacian]{A resolvent based Pohozaev identity for the\\
 spectral fractional Laplacian}
\author{Alejandro Ortega}
\address[A. Ortega]{Dpto. de Matem\'aticas Fundamentales, Facultad de Ciencias, UNED, 28040 Madrid, Spain}
\email{\tt alejandro.ortega@mat.uned.es}
\subjclass[2020]{35R11, 35J61, 49Q10, 47A60}
\keywords{Spectral Fractional Laplacian, Pohozaev identity, Domain variation, Dirichlet resolvent}

\begin{document}
\begin{abstract}
We prove a resolvent representation of the boundary term in the Pohozaev identity for bounded
weak solutions of the spectral fractional Laplace equation on bounded $C^2$ domains, for every $0<s<1$
and locally Lipschitz nonlinearities. Using the spatial deformation technique developed in \cite{Ortega} for the Riesz fractional $p$-Laplacian, we establish a comparison of spectral energies on nested domains. We also identify the resolvent boundary density with the one given by the $s$-harmonic extension.
\end{abstract}
\maketitle

\section{Introduction}
Pohozaev identities play a central role in the
analysis of elliptic PDEs, being the nonexistence results for
supercritical problems a well-known example. Roughly speaking, such identities relate 
the energy of an elliptic equation to its nonlinearity and a boundary integral.

The classical identity was established by
Pohozaev (cf. \cite{Pohozaev}) for the Laplace operator under Dirichlet boundary conditions. Subsequent
extensions include the general variational identity of Pucci and Serrin
(cf. \cite{PucciSerrin}) and the $p$-Laplacian identity of Guedda and V\'eron
(cf. \cite{GueddaVeron}).

For the fractional Laplacian defined by a singular integral, Ros-Oton
and Serra (cf. \cite{RS}) identified the boundary contribution in terms of
$u/d^s$, where $d$ denotes the distance to the boundary. Djitte, Fall
and Weth (cf. \cite{DFW}) extended this identity to general Lipschitz vector
fields. In \cite{Ortega} we developed a spatial deformation argument for the
singular integral fractional $p$-Laplacian, identifying the boundary
concentration of the first order energy remainder. By its very definition, 
the spectral fractional Laplacian depends now on the domain through the Dirichlet spectrum. 

The local realization of the spectral fractional Laplacian by means of the 
extension technique was provided by Stinga and Torrea (cf. \cite{StingaTorrea}, see 
also \cite{BCDS,Cabre2010, Caffarelli2007, CDDS}). Although a Pohozaev identity is also
known in this formulation (cf. \cite[Proposition 5.5]{BCDS}), it involves a boundary term 
depending on the $s$-harmonic extension and  
integrated over the lateral boundary of the extension cylinder.
Here we identify that integral with a density on $\partial\Omega$
expressed through local Dirichlet resolvents in $\Omega$.
Thus, we obtain a boundary representation on the original domain through local resolvent problems, while retaining the nonlocal dependence on $u$. In their recent work, Barrios-Cubas, Bonforte, Gonz\'alez and
Torres-Latorre (cf. \cite{BBGT}) established a spectral Pohozaev identity with a boundary term 
involving the Schur product of the classical
Pohozaev matrix. 

The domain comparison theorem adapts the deformation technique used in \cite{Ortega}. We compare the energy
of the same transported function on a contracted domain and on the original domain. The Balakrishnan
representation (cf. \cite{Balakrishnan}) reduces this comparison to local Dirichlet resolvents. During each domain variation, the right-hand side of the resolvent equation is fixed. The resulting Hadamard-like formula is then integrated in the spectral parameter. For local variation results we refer to \cite{ST} and references therein. The results from \cite{Grubb} supply the needed Sobolev regularity.

Since the quadratic remainder in the energy expansion on $\Omega$ is
$o(h)$ (see \eqref{eq:remainder} below), the boundary contribution is determined by the limit of
$h^{-1}\bigl(E_\Omega(u_h)-E_{\Omega_{-h}}(u_h)\bigr)$.
Formula~\eqref{eq:main-comparison} identifies this limit as a boundary
integral involving normal derivatives of Dirichlet resolvents,
providing a resolvent representation of the boundary form in
\cite{BBGT}.

\newpage
Our main result is the following.

\begin{theorem}\label{thm:intro}
Let $N\ge2$, let $\Omega\subset\R^N$ be a bounded $C^2$ domain,
and let $0<s<1$. Suppose that $f:\R\to\R$ is locally Lipschitz and
that $u\in D(\lap{\Omega}^{\frac{s}{2}})\cap L^\infty(\Omega)$ is a weak
solution of $\lap{\Omega}^su=f(u)$, in the sense of \eqref{eq:weak} below. Then, 
\[
 \mathcal B_s[u](z)=\frac{\sin(\pi s)}{\pi}\int_0^\infty t^s
 \left|\partial_\nu(-\Delta|_\Omega+t)^{-1}u(z)\right|^2\,dt,
\]
belongs to $L^1(\partial\Omega)$ and
\[
 N\int_\Omega F(u)\,dx-\frac{N-2s}{2}\int_\Omega uf(u)\,dx
 =\frac12\int_{\partial\Omega}(x\cdot\nu)\mathcal B_s[u]\,d\sigma.
\]
Here $\nu$ is the outward unit normal to $\partial\Omega$ and $F(t)=\int_0^t f(\xi)\,d\xi$.
\end{theorem}

The proof of Theorem \ref{thm:intro} relies on Lemma \ref{lem:trace}, which controls the normal derivatives of the Dirichlet resolvent; and on Lemma \ref{lem:bootstrap}, which supplies the
regularity needed for bounded weak solutions. Theorem \ref{thm:comparison} gives a first-order energy comparison on
nested domains for $u\in D(\lap{\Omega}^{\frac{r}{2}})$ with $s+1/2<r<3/2$, under the stated Sobolev regularity
assumptions. It is worth to mention that this result is independent of the particular equation satisfied by $u$. 

\textbf{Organization of the paper}: Sections \ref{sec:functional}--\ref{sec:semilinear} are devoted to the
prove Theorem~\ref{thm:intro} employing a spectral approach. In Section~\ref{sec:extension} 
we provide a second proof of Theorem \ref{thm:intro} by identifying
the boundary term in the Pohozaev identity involving the $s$-harmonic extension (cf. \cite{BCDS}) with
$\mathcal B_s[u]$. 

\section{Functional setting and the domain-comparison theorem}\label{sec:functional}

Throughout this work we assume $N\ge2$, $0<s<1$, and $\Omega\subset\R^N$ is a bounded
$C^2$ domain. For a bounded $C^2$ domain $D$,
let $-\Delta|_D$ be the positive self-adjoint Dirichlet Laplacian
in $L^2(D)$, with domain
\[
 D(-\Delta|_D)=H^2(D)\cap H_0^1(D).
\]
Let us denote by $(\lambda_j(D),\varphi_j^D)$ the eigenpairs of $-\Delta|_D$ under Dirichlet conditions, where the eigenfunctions are normalized in $L^2(D)$.
For $\theta\ge0$, let us set 
\[
 D(\lap{D}^{\frac{\theta}{2}})
 =\left\{v=\sum_jv_j\varphi_j^D:
       \norm{\lap{D}^{\frac{\theta}{2}}v}_2<\infty\right\}\quad\text{with}\quad
 \norm{\lap{D}^{\frac{\theta}{2}}v}_2^2=\sum_j\lambda_j(D)^\theta v_j^2.
\]
The energy of a function $u$ is defined as
\[
 E_D(v)=\frac12\norm{\lap{D}^{\frac{\theta}{2}}v}_2^2,
\]
where the spectral fractional Laplace operator of order $\theta$ is defined as the operator whose action is
\[
 \lap{D}^{\theta}v=\sum_j\lambda_j(D)^{\theta}v_j\varphi_j^D.
\]
Plainly, the operator $\lap{D}^{\theta}$ is well defined on functions  $v\in D(\lap{D}^{\frac{\theta}{2}})$. Let us also denote the Dirichlet resolvent by
\[
R_D(t)=(-\Delta|_D+t)^{-1},\qquad t>0.
\]
We write $R(t)=R_\Omega(t)$ and use a tilde to write $\tilde{u}$ for zero extension to $\R^N$ of a function $u$.

For $0\le\theta\le2$, we have the following identification of the operator domain in terms of the fractional Sobolev spaces (cf. \cite{Lions1972}, see also \cite{Grubb,NOS}),
\begin{equation}\label{eq:sobolev-domains}
 D(\lap{D}^{\frac{\theta}{2}})=
 \begin{cases}
 H^\theta(D),&0\le\theta<1/2,\\
 H_{00}^{\frac{1}{2}}(D),&\theta=1/2,\\
 \{v\in H^\theta(D):\Tr v=0\},&1/2<\theta\le2.
 \end{cases}
\end{equation}
For $1/2<r<3/2$, extension by zero maps functions in $H^r(D)$
with zero trace continuously into $H^r(\mathbb R^N)$ (cf. \cite{McLean}). %[Theorems 3.33 and 3.40]. 
Together with \eqref{eq:sobolev-domains}, this yields
\begin{equation}\label{eq:zero-extension}
 v\in D(\lap{D}^{\frac{r}{2}})\quad\Longrightarrow\quad
 \widetilde v\in H^r(\R^N)\quad\text{and}\quad
 \norm{\widetilde v}_{H^r(\R^N)}\le C\norm{\lap{D}^{\frac{r}{2}}v}_2.
\end{equation}
Conversely,
\[v\in H^r(\R^N)\quad\text{and}\quad\supp v\subset\overline D
 \quad\Longrightarrow\quad v|_D\in D(\lap{D}^{\frac{r}{2}})\quad \text{for}\ 1/2<r<3/2.
\]
Let us stress that zero extension is used for transport, not to define the spectral operator.\newline
For $0<s<1$, the spectral norm is controlled by the
$H^s(\mathbb R^N)$ norm of the extension by zero, say,
\begin{equation}\label{eq:form-comparison}
 \norm{\lap{D}^{\frac{s}{2}}v}_2\le C\norm{\widetilde v}_{H^s(\R^N)},
\end{equation}
whenever the right-hand side is finite (cf. \cite{McLean, NOS}). %[Theorems 3.33 and B.9] and, for $s=1/2$, use the characterization of $H_{00}^{1/2}(D)$ given in \cite[Section 2.1]{NOS}).

We use the Balakrishnan representation (cf. \cite{Balakrishnan}) and the Dirichlet resolvent to reduce the nonlocal problem associated to $\lap{D}^s$ to a problem involving only local equations.\newline
Writing a function $v$ in the eigenfunctions basis, say, $v=\sum_jv_j\varphi_j^D$, the resolvent simply reads
\[
 R_D(t)v=\sum_j\frac{v_j}{\lambda_j(D)+t}\varphi_j^D.
 \]
Note that, taking $w_t=R_D(t)v$, by the very definition of Dirichlet resolvent we have
\[
 \begin{cases}(-\Delta+t)w_t=v&\text{in }D,\\\mkern+71.9mu w_t=0&\text{on }\partial D.\end{cases}
\]
Then, the scalar identity 
\begin{equation}\label{eq:cs}
 \lambda^s=c_s\int_0^\infty t^{s-1}\frac{\lambda}{\lambda+t}\,dt,
 \qquad\text{with}\qquad c_s=\frac{\sin(\pi s)}{\pi},
\end{equation}
and 
\[
 \|v\|_2^2-t\langle v,R_D(t)v\rangle
 =\sum_j\frac{\lambda_j(D)}{\lambda_j(D)+t}v_j^2\ge0
\]
gives
\begin{equation}\label{eq:balakrishnan-energy}
 E_D(v)=\frac{c_s}{2}\int_0^\infty t^{s-1}
 \bigl(\norm{v}_2^2-t\ip{v}{R_D(t)v}\bigr)\,dt.
\end{equation}
The two terms in parentheses in \eqref{eq:balakrishnan-energy}
are integrated together. In particular,
for a source $v$ supported in $D_1\subset D_2$, the $L^2$
terms cancel when the two domain energies are subtracted. Only the
local solutions $R_{D_1}(t)v$ and $R_{D_2}(t)v$ need to be compared.

We introduce next the main object appearing  in the boundary integral term of the Pohozaev identity. In particular, the boundary term is given by 
\begin{equation}\label{eq:density}
 \mathcal B_s[u](z)=c_s\int_0^\infty t^s
 \left|\partial_\nu R(t)u(z)\right|^2\,dt,
 \qquad\text{for a.e. }z\in\partial\Omega.
\end{equation}
Note that, since $R(t):L^2(\Omega)\to H^2(\Omega)\cap H_0^1(\Omega)$, then
$\partial_\nu R(t)u$ is well defined for each $t>0$.

We next prove a uniform estimate for the normal derivative of the resolvent.  For this estimate, the nearby domains involved are of the form
$D=\Psi(\Omega)$, where $\Psi$ is a $C^2$ diffeomorphism of $\R^N$ and
\begin{equation}\label{eq:nearby-domains}
 \|\Psi-\mathrm{id}\|_{C^2(\R^N)}\le\varepsilon_0,
 \qquad 0<\varepsilon_0<\tfrac12.
\end{equation}
Here $\varepsilon_0$ is fixed sufficiently small. In particular,
$D\Psi$, $(D\Psi)^{-1}$ and their first derivatives are uniformly
bounded, and $\det D\Psi$ is bounded away from zero.

\begin{lemma}\label{lem:trace}
Let $s+1/2<r<3/2$ and $u\in D(\lap{\Omega}^{\frac{r}{2}})$. Then
\[
 \int_0^\infty t^s
 \norm{\partial_\nu R(t)u}_{L^2(\partial\Omega)}^2\,dt
 \le C\norm{\lap{\Omega}^{r/2}u}_2^2.
\]
Consequently, $\mathcal B_s[u]\in L^1(\partial\Omega)$ and is
nonnegative. The constants are uniform under \eqref{eq:nearby-domains}.
\end{lemma}

\begin{proof}
Choose
\begin{equation}\label{eq:delta}
 0<\delta<\min\{r-s-1/2,1/2\}\qquad\text{and}\qquad q=3/2+\delta<2.
\end{equation}
By the Sobolev trace theorem 
% the Sobolev trace theorem to each component of $\nabla w$:
%\[
% H^{q-1}(\Omega)\xrightarrow{\Tr}H^{q-3/2}(\partial\Omega)
% \hookrightarrow L^2(\partial\Omega),\qquad q-1=1/2+\delta>1/2.
%\]
%Since $\partial_\nu w=\sum_{i=1}^N\nu_i\Tr(\partial_iw)$,
%\[
% \|\partial_\nu w\|_{L^2(\partial\Omega)}
% \le C\sum_i\|\partial_iw\|_{H^{q-1}(\Omega)}
% \le C\|w\|_{H^q(\Omega)}.
%\]
%See \cite[Theorem 3.38]{McLean}. Taking $w=R(t)u$ 
and 
\eqref{eq:sobolev-domains}, we obtain
\[
 \norm{\partial_\nu R(t)u}_{L^2(\partial\Omega)}
 \le C\norm{R(t)u}_{H^q(\Omega)}
 \le C\norm{\lap{\Omega}^{\frac{q}{2}}R(t)u}_2.
\]
To compute the spectral estimate explicitly let us write $u=\sum_j u_j\varphi_j$. Then,
\[
 \norm{\lap{\Omega}^{\frac{q}{2}}R(t)u}_2^2
 =\sum_j\frac{\lambda_j^{q-r}}{(\lambda_j+t)^2}\lambda_j^r u_j^2
 \le\left(\sup_{\lambda>0}\frac{\lambda^{\frac{q-r}{2}}}{\lambda+t}\right)^2
       \norm{\lap{\Omega}^{\frac{r}{2}}u}_2^2.
\]
For $t\ge1$, the substitution $\lambda=t\mu$ and $0<q-r<2$ give
\[
 \norm{\lap{\Omega}^{\frac{q}{2}}R(t)u}_2
 \le\sup_{\lambda>0}
 \frac{\lambda^{\frac{q-r}{2}}}{\lambda+t}\,
 \norm{\lap{\Omega}^{r/2}u}_2
 \le Ct^{\frac{q-r}{2}-1}\norm{\lap{\Omega}^{\frac{r}{2}}u}_2.
\]
Squaring the preceding estimate and multiplying by $t^s$ gives
\[
 t^s\|\partial_\nu R(t)u\|_2^2
 \le Ct^{s+q-r-2}\norm{\lap{\Omega}^{\frac{r}{2}}u}_2^2.
\]
For $0<t\le1$, positivity of $\lambda_1$ gives a bound
independent of $t$ before multiplication by $t^s$. Hence, we get
\begin{equation}\label{eq:majorant}
 t^s\norm{\partial_\nu R(t)u}_2^2
 \le C\norm{\lap{\Omega}^{\frac{r}{2}}u}_2^2\times
 \begin{cases}
 t^s&\quad0<t\le1,\\
 t^{s-r-\frac{1}{2}+\delta}&\quad t\ge1.
 \end{cases}
\end{equation}
Indeed, for $0<t\le1$, since $q-r<2$ and $\lambda_1>0$,
\[
 \sup_{\lambda\ge\lambda_1}
 \frac{\lambda^{\frac{q-r}{2}}}{\lambda+t}
 \le
 \sup_{\lambda\ge\lambda_1}\lambda^{\frac{q-r}{2}-1}
 =\lambda_1^{\frac{q-r}{2}-1}.
\]
For $t\ge1$, using \eqref{eq:delta}, we obtain $s+q-r-2=s-r-\frac12+\delta<-1$.
Consequently,
\[
 \int_0^1 t^s\,dt=\frac{1}{s+1}<\infty
 \qquad\text{and}\qquad
 \int_1^\infty t^{s-r-\frac12+\delta}\,dt
 =\frac{1}{r-s-\frac12-\delta}<\infty.
\]
Thus the majorant is integrable on $(0,\infty)$. 

Under small $C^2$ perturbations, namely, for domains $D=\Psi(\Omega)$ satisfying
\eqref{eq:nearby-domains}, we have $\lambda_1(D)\ge c>0$
uniformly, and the constants in the trace, elliptic and
interpolation estimates can also be chosen independently
of $D$. Hence the preceding estimate holds uniformly
over this family of domains. 
\end{proof}

Let $X\in C_c^3(\R^N;\R^N)$ and let $\Phi_\tau$ be the associated flow, namely, 
\[
 \partial_\tau\Phi_\tau(x)=X(\Phi_\tau(x)),\qquad \Phi_0(x)=x.
\]
The flow is $C^3$ and satisfies $\Phi_\tau^{-1}=\Phi_{-\tau}$. The compact support of $X$ gives global existence.
Assume that, for some $\tau_0>0$, the domains
$\Omega_\tau=\Phi_\tau(\Omega)$ are nested, that is, 
\begin{equation}\label{eq:nesting}
 \Omega_{\tau_1}\subset\Omega_{\tau_2}
 \quad(-\tau_0\le\tau_1\le\tau_2\le\tau_0).
\end{equation}
Thus the domains increase with the parameter; in particular,
$\Omega_{-h}\subset\Omega_\tau\subset\Omega$ for $-h\le\tau\le0$.
A sufficient condition is $X\cdot\nu>0$ on $\partial\Omega$.
%\begin{remark}
%Let $\rho$ be the signed distance, positive outside
%$\Omega$. Compactness and continuity give a boundary neighborhood where
%$X\cdot\nabla\rho\ge c>0$. Along a backward trajectory, while it lies in this boundary neighborhood,
%\[
% \frac d{dt}\rho(\Phi_{-t}(x))
% =-X(\Phi_{-t}(x))\cdot\nabla\rho(\Phi_{-t}(x))\le-c.
%\]
%Such a trajectory cannot cross from $\Omega$ to $\Omega^c$, at a
%first crossing $\rho$ would have to increase through zero. 
%\end{remark}
Hence
$\Phi_{-t}(\Omega)\subset\Omega$ for small $t\ge0$, and
\[
 \Phi_{\tau_1}(\Omega)
 =\Phi_{\tau_2}\bigl(\Phi_{-(\tau_2-\tau_1)}(\Omega)\bigr)
 \subset\Phi_{\tau_2}(\Omega)\qquad \text{for}\ \tau_1\le\tau_2.
\]

We take $\tau_0>0$ small enough so that \eqref{eq:nearby-domains} holds for
$\Psi=\Phi_\eta$ whenever $|\eta|\le2\tau_0$. This controls both the
individual domains and the maps between them as $\Phi_{\tau_2}\circ\Phi_{\tau_1}^{-1}
 =\Phi_{\tau_2-\tau_1}$ for $ |\tau_2-\tau_1|\le2\tau_0$. Consequently, \eqref{eq:form-comparison} and the trace and
elliptic estimates hold on every $\Omega_\tau$,
$|\tau|\le\tau_0$, with constants independent of $\tau$.

Let us also note that we can always choose a $X\in C_c^\infty(\R^N;\R^N)$ such that
$X\cdot\nu>0$ on $\partial\Omega$. Indeed, by continuity of
$\nu$ and compactness of $\partial\Omega$, there exist a finite
open cover $\{U_i\}$ of $\partial\Omega$ and points
$z_i\in U_i\cap\partial\Omega$ such that $\nu(z_i)\cdot\nu(z)>\frac12$ for every $z\in U_i\cap\partial\Omega$.
Let $\chi_i\in C_c^\infty(U_i)$ satisfy $\chi_i\ge0$ and
$\sum_i\chi_i=1$ near $\partial\Omega$. Then, 
\[
 X(x)=\sum_i\chi_i(x)\nu(z_i)\in C_c^\infty(\R^N;\R^N)\qquad\text{and}\qquad X(z)\cdot\nu(z) >\frac12\sum_i\chi_i(z)=\frac12.
\]
For $0<h<\tau_0$, let us define the transported function
\begin{equation}\label{eq:transport}
 u_h(x)=\widetilde u(\Phi_h(x)),\qquad
 \supp u_h\subset\overline{\Omega_{-h}}.
\end{equation}
Since $\Phi_h^{-1}=\Phi_{-h}$, then $\Phi_h(x)\in\overline\Omega$ iff $x\in\Phi_{-h}(\overline\Omega)$.
The single function $\widetilde u\circ\Phi_h$ is defined on $\R^N$ and
vanishes outside $\overline{\Omega_{-h}}$. In $E_{\Omega_\tau}(u_h)$
we restrict that function to $\Omega_\tau$; we do not change it again.
In particular,
\[
 \int_{\Omega_\tau}|u_h|^2\,dx=\int_{\Omega_{-h}}|u_h|^2\,dx
 \qquad(-h\le\tau\le0).
\]
In Theorem \ref{thm:comparison} below, $h>0$ is fixed while the domain varies
through $\Omega_\tau$, $-h\le\tau\le0$. The argument is the same
function $u_h$ for every $\tau$. Only after subtracting the endpoint
energies do we let $h\downarrow0$; at that stage $u_h$ also varies.

\begin{theorem}\label{thm:comparison}
Assume \eqref{eq:nesting}, $s+1/2<r<3/2$, and
$u\in D(\lap{\Omega}^{r/2})$. Then 
\[u_h\in D(\lap{\Omega_\tau}^{s/2})\qquad\text{for}\ -h\le\tau\le0,
\] 
and
\begin{equation}\label{eq:main-comparison}
 \lim_{h\downarrow0}
 \frac{E_\Omega(u_h)-E_{\Omega_{-h}}(u_h)}h
 =-\frac12\int_{\partial\Omega}
 (X\cdot\nu)\mathcal B_s[u]\ds,
\end{equation}
where $\mathcal B_s[u]$ is given by \eqref{eq:density}.
\end{theorem}
 
\begin{corollary}\label{cor:dilation}
Let $\Omega$ be a star-shaped domain with respect to the origin and
$u\in D(\lap{\Omega}^{r/2})$, where $s+1/2<r<3/2$.
Then,
\[
 \lim_{h\downarrow0}
 \frac{E_\Omega(u_h)-E_{\Omega_{-h}}(u_h)}h
 =-\frac12\int_{\partial\Omega}(x\cdot\nu)
 \left[\frac{\sin(\pi s)}{\pi}
 \int_0^\infty t^s
 |\partial_\nu(-\Delta|_\Omega+t)^{-1}u|^2\,dt\right]\ds.
\]
\end{corollary}

\begin{proof}
%First, for a field equal to $X(x)=x$ near $\overline\Omega$, we have $\Phi_\tau(x)=e^\tau x$ 
%near $\overline\Omega$; hence the contracted domain and datum are
%$\Omega_h=e^{-h}\Omega$ and $u_h(x)=\widetilde u(e^hx)$ respectively.\newline
Let $X\in C_c^\infty(\R^N;\R^N)$ satisfy $X(x)=x$
in a neighborhood of $\overline\Omega$. For sufficiently small
$|\tau|$, its flow satisfies $ \Phi_\tau(x)=e^\tau x$ for $x\in\overline\Omega$ so that $\Omega_\tau=e^\tau\Omega$. Since $\Omega$ is star-shaped with respect to the origin,
these domains satisfy \eqref{eq:nesting}. Therefore,
Theorem~\ref{thm:comparison} applies.
\end{proof}

\begin{remark}\label{rem:scope}
Theorem~\ref{thm:comparison} assumes no equation for $u$, 
the comparison holds for every $u\in D(\lap{\Omega}^{r/2})$ in the
stated range. The nesting property ensures that
the same source is admissible on both domains. An arbitrary signed
deformation need not preserve membership in $D(\lap{\Omega}^{s/2})$.
Accordingly, \eqref{eq:main-comparison} cannot be extended to such
deformations merely by linearity. 
\end{remark}

\section{Proof of Theorem \ref{thm:comparison}}\label{sec:comparison-proof}

For each $t>0$, we first solve the local equation on the varying domain
with a fixed source $g$. The derivative of
$\langle g,R_{\Omega_\tau}(t)g\rangle$ is then expressed as a boundary
integral by Lemma~\ref{lem:hadamard} below. Integrating that derivative between
two domain parameters gives the resolvent difference needed in the
energy representation \eqref{eq:balakrishnan-energy}.
%\[
% \text{local equation }(-\Delta+t)w=g
% \quad\longrightarrow\quad
% \frac d{d\tau}\langle g,R_{\Omega_\tau}(t)g\rangle
% \quad\longrightarrow\quad
% E_\Omega(u_h)-E_{\Omega_{-h}}(u_h).
%\]
To conclude, we take $g=u_h$ and integrate from $\tau=-h$ to $0$,
keeping $h$ and $u_h$ fixed. Only afterwards do we integrate in $t$
and let $h\downarrow0$. Lemma~\ref{lem:uniform} controls the varying
sources and normal traces, while Lemma~\ref{lem:trace} supplies an
integrable bound in $t$ for the final limit.

\begin{lemma}\label{lem:hadamard}
Let $a<b$ be sufficiently small, and let
$g\in L^2(\Omega_a)$ be extended by zero to $\Omega_b$. For fixed
$t>0$, let $w_\tau=(-\Delta|_{\Omega_\tau}+t)^{-1}g$. Then
\begin{equation}\label{eq:hadamard}
 \ip{g}{w_b}-\ip{g}{w_a}
 =\int_a^b\int_{\partial\Omega_\tau}
 (X\cdot\nu_\tau)|\partial_{\nu_\tau}w_\tau|^2
 \,d\sigma_\tau\,d\tau.
\end{equation}
All the scalar products on the left may be taken over $\Omega_b$,
using zero extension.
\end{lemma}

\begin{proof}
First let $g\in C_c^\infty(\Omega_a)$, extended by zero and kept fixed.
We justify the derivative in the domain parameter before using Green's
formula. Set
\begin{equation}\label{eq:domain-coefficients}
 v_\tau(x)=w_\tau(\Phi_\tau(x)),\quad
 J_\tau=\det D\Phi_\tau,\quad
 C_\tau=J_\tau(D\Phi_\tau)^{-1}(D\Phi_\tau)^{-T}.
\end{equation}
In the weak equation for $w_\tau\in H_0^1(\Omega_\tau)$, take
$\eta=\zeta\circ\Phi_\tau^{-1}$, with $\zeta\in H_0^1(\Omega)$.
The substitution $y=\Phi_\tau(x)$ gives $dy=J_\tau\,dx$, and both
gradients are transformed by $(D\Phi_\tau)^{-T}$. Thus, the equation becomes
\[
 \int_\Omega(C_\tau\nabla v_\tau\cdot\nabla\zeta
                     +tJ_\tau v_\tau\zeta)\,dx
 =\int_\Omega J_\tau(g\circ\Phi_\tau)\zeta\,dx.
\]
We denote the resulting bilinear form and source functional by
\[
 b_\tau(v,\zeta)=\int_\Omega
 (C_\tau\nabla v\cdot\nabla\zeta+tJ_\tau v\zeta)\,dx
 \qquad\text{and}\qquad
 \ell_\tau(\zeta)=\int_\Omega J_\tau(g\circ\Phi_\tau)\zeta\,dx.
\]
The equation is then 
\[b_\tau(v_\tau,\zeta)=\ell_\tau(\zeta)\qquad\text{for every}\
\zeta\in H_0^1(\Omega).\] 
Its domain and test space no longer depend
on $\tau$ and only the coefficients and the source functional vary.

Consequently, since $v_{\tau+k},v_\tau\in H_0^1(\Omega)$ the difference $v_{\tau+k}-v_\tau$ belongs to this same space and can
be used as a test function when comparing two parameters.

The uniform convergence
$D\Phi_\tau\to I$ and $J_\tau\to1$ gives
$J_\tau\ge1/2$ and both 
$\|D\Phi_\tau\|_\infty,\|(D\Phi_\tau)^{-1}\|_\infty\le2$, for $|\tau|$ small enough.
In particular, $|(D\Phi_\tau)^{-T}\xi|\ge|\xi|/2$, so
\[
 \xi\cdot C_\tau(x)\xi
 =J_\tau(x)|(D\Phi_\tau(x))^{-T}\xi|^2\ge\tfrac18|\xi|^2.
\]
Recalling $\|v\|_{H_0^1}=\|\nabla v\|_2$, this implies
$b_\tau(v,v)\ge\frac18\|v\|_{H_0^1}^2$. Poincar\'e inequality and the bounded coefficients also give
$|b_\tau(v,\zeta)|\le C_t\|v\|_{H_0^1}\|\zeta\|_{H_0^1}$.
Testing with $v_\tau$ and changing variables in the source term, yields
\[
 \tfrac18\|v_\tau\|_{H_0^1}^2
 \le |\ell_\tau(v_\tau)|
 \le C\|g\|_2\|v_\tau\|_{H_0^1},
 \qquad \sup_\tau\|v_\tau\|_{H_0^1}\le C\|g\|_2.
\]

On the other hand, the coefficients are continuously differentiable in $\tau$. Indeed, applying the Liouville's formula to
$\partial_\tau D\Phi_\tau=(DX\circ\Phi_\tau)D\Phi_\tau$ produces,
\[
 \dot J_\tau=J_\tau(\operatorname{div}X)\circ\Phi_\tau,\qquad
 \partial_\tau(g\circ\Phi_\tau)=(X\cdot\nabla g)\circ\Phi_\tau.
\]
The derivative of $C_\tau$ follows by differentiating its displayed
matrix product. In particular,
\begin{equation}\label{pepo}
\begin{split}
 \dot b_\tau(v,\zeta)
 &=\int_\Omega(\dot C_\tau\nabla v\cdot\nabla\zeta
                       +t\dot J_\tau v\zeta)\,dx,\\
 \dot\ell_\tau(\zeta)
 &=\int_\Omega[\dot J_\tau(g\circ\Phi_\tau)
            +J_\tau(X\cdot\nabla g)\circ\Phi_\tau]\zeta\,dx.
\end{split}
\end{equation}

The above identities establish the differentiability
of $b_\tau$ and $\ell_\tau$, with their arguments fixed.
We now prove that the solution $v_\tau$ is differentiable
as an $H_0^1(\Omega)$-valued function of $\tau$.

Subtract the equations at $\tau+k$ and $\tau$,
\[
 b_\tau(v_{\tau+k}-v_\tau,\zeta)
 =(\ell_{\tau+k}-\ell_\tau)(\zeta)
   -(b_{\tau+k}-b_\tau)(v_{\tau+k},\zeta).
\]
From \eqref{pepo} and the definition of dual norm we get
$\|\ell_{\tau+k}-\ell_\tau\|_{H^{-1}}
+\|b_{\tau+k}-b_\tau\|\le C_t|k|$.
Testing with $\zeta=v_{\tau+k}-v_\tau$ and using coercivity, we obtain
\begin{equation}\label{pope}
 c\|v_{\tau+k}-v_\tau\|_{H_0^1}^2
 \le C_t|k|\bigl(1+\|v_{\tau+k}\|_{H_0^1}\bigr)
               \|v_{\tau+k}-v_\tau\|_{H_0^1}.
\end{equation}
The uniform bound for $v_{\tau+k}$ thus gives
$\|v_{\tau+k}-v_\tau\|_{H_0^1}\le C_t|k|$.
After division by $k$, the equation becomes
\[
 b_\tau\left(\frac{v_{\tau+k}-v_\tau}{k},\zeta\right)
 =\frac{\ell_{\tau+k}-\ell_\tau}{k}(\zeta)
  -\frac{b_{\tau+k}-b_\tau}{k}(v_{\tau+k},\zeta).
\]
We first construct a candidate for the derivative by passing formally
to the limit in this equation. The required functional is well defined. Indeed, if 
$C_P$ is the Poincar\'e constant on $\Omega$, then
\begin{align*}
 \|\dot\ell_\tau\|_{H^{-1}}
 &\le C_P\bigl(\|\dot J_\tau\|_\infty\|g\circ\Phi_\tau\|_2
       +\|J_\tau\|_\infty\|(X\cdot\nabla g)\circ\Phi_\tau\|_2\bigr),\\
 \|\dot b_\tau\|
 &\le\|\dot C_\tau\|_\infty+tC_P^2\|\dot J_\tau\|_\infty.
\end{align*}
Both bounds are finite, since $g$ is smooth and the flow coefficients
are continuously differentiable. In particular,
\[
 |\dot\ell_\tau(\zeta)-\dot b_\tau(v_\tau,\zeta)|
 \le\bigl(\|\dot\ell_\tau\|_{H^{-1}}
       +\|\dot b_\tau\|\|v_\tau\|_{H_0^1}\bigr)\|\zeta\|_{H_0^1}.
\]
Since $b_\tau$ is continuous and coercive on $H_0^1(\Omega)$, the Lax--Milgram theorem 
gives a unique $\dot v_\tau\in H_0^1(\Omega)$ with
\[
 b_\tau(\dot v_\tau,\zeta)
 =\dot\ell_\tau(\zeta)-\dot b_\tau(v_\tau,\zeta)
 \qquad \text{for all}\ \zeta\in H_0^1(\Omega).
\]
At this point, $\dot v_\tau$ is only the solution of this variational
problem. To show that it is the derivative, subtract its equation
from the difference quotient equation and test with
$(v_{\tau+k}-v_\tau)/k-\dot v_\tau$. Coercivity gives
\[
 \left\|\frac{v_{\tau+k}-v_\tau}{k}-\dot v_\tau\right\|_{H_0^1}
 \le C\bigg(\left\|\frac{\ell_{\tau+k}-\ell_\tau}{k}-\dot\ell_\tau\right\|_{H^{-1}}+\left\|\frac{b_{\tau+k}-b_\tau}{k}-\dot b_\tau\right\|
                  \|v_{\tau+k}\|_{H_0^1}
       +\|\dot b_\tau\|\|v_{\tau+k}-v_\tau\|_{H_0^1}\bigg).
\]
The first two differences on the right side tend to zero. The remaining factors are
bounded, and the last difference is $O(|k|)$ by \eqref{pope}.
Thus the left-hand side tends to zero. Subtracting the variational equations for $\dot v_{\tau+k}$
and $\dot v_\tau$ and using uniform coercivity, we also obtain
\[
 \|\dot v_{\tau+k}-\dot v_\tau\|_{H_0^1(\Omega)}
 \to0
 \qquad\text{as }k\to0.
\]
Here we use the continuity of $b_\tau$ and $\dot b_\tau$
in the norm of bilinear forms, of $\dot\ell_\tau$ in
$H^{-1}(\Omega)$, and of $v_\tau$ in $H_0^1(\Omega)$.
This makes $\dot v_\tau$ continuous in $H_0^1(\Omega)$ as $\tau$ varies.

Next, we return to the original coordinates. For a fixed point $y$ inside
$\Omega_\tau$,
\[
 w_\tau(y)=v_\tau(\Phi_\tau^{-1}(y)),\qquad
 \partial_\tau\Phi_\tau^{-1}(y)
 =-D\Phi_\tau^{-1}(y)X(y).
\]
The second identity follows by differentiating
$\Phi_\tau(\Phi_\tau^{-1}(y))=y$. The chain rule therefore gives
\begin{align*}
 w'_\tau(y)
 &=\dot v_\tau(\Phi_\tau^{-1}(y))
   -\nabla v_\tau(\Phi_\tau^{-1}(y))\cdot D\Phi_\tau^{-1}(y)X(y)\\
 &=\dot v_\tau(\Phi_\tau^{-1}(y))-X(y)\cdot\nabla w_\tau(y).
\end{align*}

%We justify this chain rule in the spaces needed for Green's formula.
%The preceding argument gives $\dot v_\tau\in H_0^1(\Omega)$ and
%convergence to it of the difference quotients in $H_0^1$.
%Separately, elliptic regularity gives $v_\tau\in H^2(\Omega)$.
%On a compact subdomain of $\Omega_\tau$, for small $k$ we may write
%\begin{align*}
% \frac{w_{\tau+k}-w_\tau}{k}
% &=\left(\frac{v_{\tau+k}-v_\tau}{k}\right)\circ\Phi_{\tau+k}^{-1}
%   +\frac{v_\tau\circ\Phi_{\tau+k}^{-1}
%                  -v_\tau\circ\Phi_\tau^{-1}}{k}.
%\end{align*}
%The first term converges in $H^1$ to
%$\dot v_\tau\circ\Phi_\tau^{-1}$ by boundedness and strong continuity
%of composition. The second converges in $H^1$ to
%$-X\cdot\nabla w_\tau$: this follows first for smooth $v_\tau$ by
%the chain rule, then by approximation in $H^2$.
%Both terms in the resulting formula for $w'_\tau$ belong to
%$H^1(\Omega_\tau)$; no $H^2$ regularity of $\dot v_\tau$ is needed.
%%The preceding chain rule holds in $H^1_{\mathrm{loc}}(\Omega_\tau)$,
%%by approximation in $H^2(\Omega)$. Moreover,
%%$\dot v_\tau\in H_0^1(\Omega)$ and
%%$w_\tau\in H^2(\Omega_\tau)$ imply
%%\[
%% \dot v_\tau\circ\Phi_\tau^{-1}\in H_0^1(\Omega_\tau),
%% \qquad
%% X\cdot\nabla w_\tau\in H^1(\Omega_\tau).
%%\]
%%Thus $w'_\tau\in H^1(\Omega_\tau)$, as required below
%%for Green's formula.

This construction has two consequences. First, the source $g$ is fixed,
so differentiation against tests compactly supported in $\Omega_\tau$
gives $(-\Delta+t)w'_\tau=0$. Second,
$\operatorname{Tr}\dot v_\tau=0$, whereas the zero trace of $w_\tau$
and its $H^2$ regularity give
$\operatorname{Tr}\nabla w_\tau=\nu_\tau\partial_{\nu_\tau}w_\tau$.
Taking the trace of the formula for $w'_\tau$ therefore yields
$\Tr w'_\tau=-X\cdot\Tr(\nabla w_\tau)=-(X\cdot\nu_\tau)\partial_{\nu_\tau}w_\tau$.
That is,
\begin{equation}\label{eq:shape-equation}
 \begin{cases}
 (-\Delta+t)w'_\tau=0&\text{in }\Omega_\tau,\\
 \Tr w'_\tau=-(X\cdot\nu_\tau)\partial_{\nu_\tau}w_\tau
 &\text{on }\partial\Omega_\tau.
 \end{cases}
\end{equation}
Testing the first line of
\eqref{eq:shape-equation} with $w_\tau\in H_0^1(\Omega_\tau)$ gives
\[
 \int_{\Omega_\tau}(\nabla w'_\tau\cdot\nabla w_\tau
                           +tw'_\tau w_\tau)\,dx=0.
\]
Also, since the support of $g$ is fixed inside every
$\Omega_\tau$, the derivative of $\langle g,w_\tau\rangle$ is
$\langle g,w'_\tau\rangle$. Consequently, 
\begin{align*}
 \frac d{d\tau}\langle g,w_\tau\rangle
 &=\int_{\Omega_\tau}(-\Delta+t)w_\tau\,w'_\tau\,dx\\
 &=\int_{\Omega_\tau}(\nabla w_\tau\cdot\nabla w'_\tau
                         +tw_\tau w'_\tau)\,dx
   -\int_{\partial\Omega_\tau}\partial_{\nu_\tau}w_\tau\,\Tr w'_\tau\,d\sigma_\tau\\
 &=\int_{\partial\Omega_\tau}
   (X\cdot\nu_\tau)|\partial_{\nu_\tau}w_\tau|^2\,d\sigma_\tau.
\end{align*}
Integration from $a$ to $b$ proves \eqref{eq:hadamard} for smooth $g$.

To conclude the result for a general source $g\in L^2$, choose
$g_n\in C_c^\infty(\Omega_a)$ with $g_n\to g$ in $L^2$ and put
$w_{n,\tau}=R_{\Omega_\tau}(t)g_n$.
%{\color{blue}
%To see why the elliptic constant is uniform, set
%$W_{n,\tau}=(w_{n,\tau}-w_\tau)\circ\Phi_\tau$.
%Using \eqref{eq:domain-coefficients}, its equation on $\Omega$ is
%\[
% -\diver(C_\tau\nabla W_{n,\tau})+tJ_\tau W_{n,\tau}
% =J_\tau[(g_n-g)\circ\Phi_\tau],\qquad
% W_{n,\tau}=0\quad\text{on }\partial\Omega.
%\]
%The matrices $C_\tau$ have one common ellipticity lower bound and
%uniformly bounded $C^1$ norms; the functions $J_\tau$ are uniformly
%bounded. The fixed-domain estimate
%\cite[Section 6.3.2, Theorem 4]{Evans} therefore gives
%\[
% \|W_{n,\tau}\|_{H^2(\Omega)}
% \le C_t\bigl(\|g_n-g\|_2+\|W_{n,\tau}\|_2\bigr).
%\]
%Testing the original resolvent equation with $w_{n,\tau}-w_\tau$
%gives $\|w_{n,\tau}-w_\tau\|_2\le t^{-1}\|g_n-g\|_2$.
%Changing variables bounds $\|W_{n,\tau}\|_2$ by the same quantity
%up to a uniform factor. Finally, composition with $\Phi_\tau^{-1}$
%is uniformly bounded in $H^2$ by the chain rule and the uniform
%$C^2$ bounds for the maps and their inverses. 
%}
The uniform elliptic estimate on the domains $\Omega_\tau$ (cf. \cite[\S 6.3.2]{Evans}) gives
\[
 \sup_{\tau\in[a,b]}
 \|w_{n,\tau}-w_\tau\|_{H^2(\Omega_\tau)}
 \le C_t\|g_n-g\|_{L^2(\Omega_a)}
 \to0.
\]
By the uniform trace estimate,
\[
 \sup_{\tau\in[a,b]}
 \|\partial_{\nu_\tau}w_{n,\tau}
       -\partial_{\nu_\tau}w_\tau\|_{L^2(\partial\Omega_\tau)}
 \to0.
\]
At the endpoints $\eta=a,b$, the $L^2$ resolvent bound gives
\[
\begin{aligned}
 \bigl|\langle g_n,w_{n,\eta}\rangle
       -\langle g,w_\eta\rangle\bigr|
 &\le \|g_n-g\|_2\|w_{n,\eta}\|_2
      +\|g\|_2\|w_{n,\eta}-w_\eta\|_2\\
 &\le t^{-1}\bigl(\|g_n\|_2+\|g\|_2\bigr)
             \|g_n-g\|_2
 \longrightarrow0.
\end{aligned}
\]
For the normal derivatives, Cauchy--Schwarz gives
\[
 \big\||\partial_{\nu_\tau}w_{n,\tau}|^2
       -|\partial_{\nu_\tau}w_\tau|^2\big\|_{L^1(\partial\Omega_\tau)}
 \le C_t(\|g_n\|_2+\|g\|_2)\|g_n-g\|_2.
\]
The constants may depend on the fixed $t$, but not on
$n$ or $\tau\in[a,b]$; the trace constants are uniform for the same
changes of variables. The boundary integrals and endpoint scalar
products therefore converge, proving \eqref{eq:hadamard} for $g\in L^2$.
\end{proof}

\begin{lemma}\label{lem:uniform}
Under the hypotheses of Theorem~\ref{thm:comparison}, let
\[
 w_{h,\tau,t}=(-\Delta|_{\Omega_\tau}+t)^{-1}u_h,
 \qquad -h\le\tau\le0.
\]
Then
\begin{equation}\label{eq:uniform-source}
 \sup_{0<h<h_0}\sup_{-h\le\tau\le0}
 \norm{\lap{\Omega_\tau}^{r/2}u_h}_2
 \le C\norm{\lap{\Omega}^{r/2}u}_2.
\end{equation}
For every fixed $t>0$,
\[
 \sup_{-h\le\tau\le0}
 \|(\partial_{\nu_\tau}w_{h,\tau,t})\circ\Phi_\tau 
 -\partial_\nu R(t)u\|_{L^2(\partial\Omega)}\to0,\qquad \text{as}\ h\downarrow0.
\]
\end{lemma}

\begin{proof}
For $v\in C_c^\infty(\R^N)$, the change of variables $y=\Phi_h(x)$ produces
\[
 \|v\circ\Phi_h\|_2^2
 =\int_{\R^N}|v(y)|^2J_{-h}(y)\,dy\le C\|v\|_2^2.
\]
The chain rule gives
\begin{align*}
 \nabla(v\circ\Phi_h)
 &=D\Phi_h^T(\nabla v)\circ\Phi_h,\\
 \partial_{ij}(v\circ\Phi_h)
 &=\sum_{k,\ell}(\partial_{k\ell}v)\circ\Phi_h\,
       \partial_i(\Phi_h)_k\,\partial_j(\Phi_h)_\ell
   +\sum_k(\partial_kv)\circ\Phi_h\,\partial_{ij}(\Phi_h)_k.
\end{align*}
The first two derivatives of $\Phi_h$ and the inverse Jacobian are
uniformly bounded for small $h$. Thus
\[
 \|v\circ\Phi_h\|_{H^2(\R^N)}\le C\|v\|_{H^2(\R^N)},
 \qquad
 \|v\circ\Phi_h\|_{H^r(\R^N)}\le C\|v\|_{H^r(\R^N)}
 \quad(0\le r\le2),
\]
where the second estimate follows by interpolation and density (cf. \cite{McLean}).

To verify strong continuity for arbitrary $v\in H^r(\R^N)$,
choose $v_n\in C_c^\infty(\R^N)$ with $v_n\to v$ in $H^r$. Hence
\[
 \|v\circ\Phi_h-v\|_{H^r}
 \le(C+1)\|v-v_n\|_{H^r}
      +\|v_n\circ\Phi_h-v_n\|_{H^r}.
\]
For fixed $n$, the functions $v_n$ and $v_n\circ\Phi_h$
have support in a common compact set for all $|h|$ small enough.
Since $v_n$ is smooth and $\Phi_h\to\mathrm{Id}$ in $C^2$
on this set,
\[
 \|v_n\circ\Phi_h-v_n\|_{H^2(\R^N)}\to0,
\]
and hence the same convergence holds in $H^r(\R^N)$.
Taking $h\to0$ in the preceding estimate gives
\[
 \limsup_{h\to0}\|v\circ\Phi_h-v\|_{H^r(\R^N)}
 \le (C+1)\|v-v_n\|_{H^r(\R^N)}.
\]
Letting $n\to\infty$ proves strong continuity.
Applying these statements to $v=\widetilde u$, we obtain
\[
 \|u_h\|_{H^r(\R^N)}\le C\|\widetilde u\|_{H^r(\R^N)}\qquad\text{and}\qquad
 \|u_h-\widetilde u\|_{H^r(\R^N)}\to 0
 \quad \text{as }h\downarrow0.
\]
Since $\Phi_h^{-1}=\Phi_{-h}$ and $-h\le\tau\le0$,
\[
 \supp u_h\subset\overline{\Omega_{-h}}\subset\overline{\Omega_\tau},
 \qquad \Tr_{\partial\Omega_\tau}u_h=0\quad(r>1/2).
\]
The change of variables $x\to\Phi_\tau(x)$ and its inverse have uniform bounds in $L^2$ and in $H^2\cap H_0^1$. 
Thus, interpolation and \eqref{eq:sobolev-domains} produce
\[\left\|\lap{\Omega_\tau}^{\frac{r}{2}} u\right\|_2\leq C\|u_h\|_{H^r(\Omega_\tau)} 
\leq C\|\widetilde u \|_{H^r(\mathbb{R}^N)}\leq \left\|\lap{\Omega}^{\frac{r}{2}} u \right\|_2,\]
and we get \eqref{eq:uniform-source}. Note that, since $r>s$ and $\lambda_1(\Omega_\tau)\ge c>0$, we have 
\[
\left \|\lap{\Omega_\tau}^{\frac{s}{2}}u_h\right\|_2^2
 \le c^{\,s-r}\left\|\lap{\Omega_\tau}^{\frac{r}{2}}u_h\right\|_2^2<\infty,
\]
so $u_h$ belongs to $D(\lap{\Omega_\tau}^{\frac{s}{2}})$ for each $-h\le\tau\le0$. To conclude, we address the convergence on the fixed domain. Define
\[v_{h,\tau,t}(x)=w_{h,\tau,t}(\Phi_\tau(x)),\] 
and use $J_\tau,C_\tau$ from \eqref{eq:domain-coefficients}. For $\zeta\in H_0^1(\Omega)$, take
$\eta=\zeta\circ\Phi_\tau^{-1}$ in the weak formulation of
$(-\Delta+t)w_{h,\tau,t}=u_h$ on $\Omega_\tau$.
Changing variables $y=\Phi_\tau(x)$, we obtain
\[
 \int_\Omega(C_\tau\nabla v_{h,\tau,t}\cdot\nabla\zeta
                  +tJ_\tau v_{h,\tau,t}\zeta)\,dx
 =\int_\Omega J_\tau(\widetilde u\circ\Phi_{h+\tau})\zeta\,dx.
\]
Let us note that, since $u_h=\widetilde u\circ\Phi_h$ and the flow satisfies
$\Phi_h\circ\Phi_\tau=\Phi_{h+\tau}$, we have $u_h\circ\Phi_\tau=\widetilde u\circ\Phi_{h+\tau}$. Thus, on $\Omega$,
\begin{equation}\label{eq:pullback}
 \begin{cases}
 -\diver(C_\tau\nabla v_{h,\tau,t})+tJ_\tau v_{h,\tau,t}
       =J_\tau(\widetilde u\circ\Phi_{h+\tau})&\qquad\text{on }\Omega,\\
 \mkern+177mu v_{h,\tau,t}=0&\qquad\text{on }\partial\Omega.
 \end{cases}
\end{equation}
Write $w=R(t)u$ and $z=v_{h,\tau,t}-w$. Since $(-\Delta+t)w=u$,
\[
 -\diver(C_\tau\nabla w)+tJ_\tau w
 =u-\diver((C_\tau-I)\nabla w)+t(J_\tau-1)w.
\]
Subtracting the above identity from \eqref{eq:pullback}, we get
\[
 \begin{cases}
 -\diver(C_\tau\nabla z)+tJ_\tau z
 =J_\tau(\widetilde u\circ\Phi_{h+\tau})-u
   +\diver((C_\tau-I)\nabla w)-t(J_\tau-1)w&\qquad\text{on }\Omega,\\
 \mkern+148mu z=0&\qquad\text{on }\partial\Omega.
 \end{cases}
\]
For any $\psi\in H^2(\Omega)$,
\[
 \|\diver((C_\tau-I)\nabla\psi)\|_2
 \le C\|C_\tau-I\|_{W^{1,\infty}}\|\psi\|_{H^2}.
\]
We rewrite the equation for $z$ as
\[
 (-\Delta+t)z
 =J_\tau(\widetilde u\circ\Phi_{h+\tau})-u
  +\diver\bigl((C_\tau-I)\nabla(w+z)\bigr)
  -t(J_\tau-1)(w+z).
\]
Since $z=0$ on $\partial\Omega$, integration by parts gives
\[
 t\|z\|_2^2
 \le \|\nabla z\|_2^2+t\|z\|_2^2
 =\int_\Omega z(-\Delta+t)z\,dx
 \le \|z\|_2\|(-\Delta+t)z\|_2.
\]
Thus $\|z\|_2\le t^{-1}\|(-\Delta+t)z\|_2$.
Combining this bound with the elliptic regularity estimate
in \cite[\S 6.3.2]{Evans}, we find
\[
 \|z\|_{H^2(\Omega)}
 \le C_t\bigl(\|(-\Delta+t)z\|_2+\|z\|_2\bigr)
 \le C_t\|(-\Delta+t)z\|_2.
\]
Estimating the right hand side of the equation for $z$, we obtain
\[
 \|z\|_{H^2}\le C_t\Bigl(\|J_\tau(\widetilde u\circ\Phi_{h+\tau})-u\|_2
 +[\|C_\tau-I\|_{W^{1,\infty}}+\|J_\tau-1\|_\infty] (\|w\|_{H^2}+\|z\|_{H^2})\Bigr).
\]
As $\tau\to0$, $C_\tau\to I$ in $W^{1,\infty}$ and $J_\tau\to1$
uniformly. For each fixed $t>0$ and sufficiently small $h$, the term
containing $\|z\|_{H^2}$ is absorbed into the left-hand side, uniformly
for $-h\le\tau\le0$. Hence
\begin{align*}
 \|z\|_{H^2}
 \le C_t\bigl(\|J_\tau(\widetilde u\circ\Phi_{h+\tau})-u\|_2+[\|C_\tau-I\|_{W^{1,\infty}}+\|J_\tau-1\|_\infty]\|w\|_{H^2}\bigr).
\end{align*}
For the source term, using $0\le h+\tau\le h$ and $\widetilde u=u$ on
$\Omega$, we have
\[\sup_{-h\le\tau\le0}
   \|J_\tau(\widetilde u\circ\Phi_{h+\tau})-u\|_{L^2(\Omega)}\le C\sup_{0\le a\le h}
      \|\widetilde u\circ\Phi_a-\widetilde u\|_{L^2(\R^N)}
      +\sup_{|\tau|\le h}\|J_\tau-1\|_\infty\|u\|_2
      \longrightarrow0.
\]
Since $\widetilde u\circ\Phi_a\to\widetilde u$ in
$L^2(\R^N)$ as $a\to0$, we have
\[
 \sup_{0\le a\le h}
 \|\widetilde u\circ\Phi_a-\widetilde u\|_{L^2(\R^N)}
 \to0
 \qquad\text{as }h\downarrow0.
\]
Moreover, the convergence of $C_\tau$ and $J_\tau$ gives
\[
 \sup_{|\tau|\le h}
 \bigl(
   \|C_\tau-I\|_{W^{1,\infty}(\Omega)}
   +\|J_\tau-1\|_{L^\infty(\Omega)}
 \bigr)
 \to0.
\]
For each fixed $t>0$, the estimate for
$z=v_{h,\tau,t}-R(t)u$ therefore yields
\begin{equation}\label{eq:h2-convergence}
 \sup_{-h\le\tau\le0}
 \|v_{h,\tau,t}-R(t)u\|_{H^2(\Omega)}
 \to0
 \qquad\text{as }h\downarrow0.
\end{equation}

We conclude with the bound for the normal derivative. Let $z\in\partial\Omega$ and recall that 
\[
 \nu_\tau(\Phi_\tau(z))
 =\frac{(D\Phi_\tau(z))^{-T}\nu(z)}
        {|(D\Phi_\tau(z))^{-T}\nu(z)|},
 \qquad z\in\partial\Omega.
\]
Since $v_{h,\tau,t}=0$ on $\partial\Omega$, we also have $\nabla v_{h,\tau,t}=\nu\partial_\nu v_{h,\tau,t}$ on $\partial\Omega$, in
the trace sense. By the chain rule,
\[
 (\nabla w_{h,\tau,t})\circ\Phi_\tau
 =(D\Phi_\tau)^{-T}\nabla v_{h,\tau,t}
 =(D\Phi_\tau)^{-T}\nu\,\partial_\nu v_{h,\tau,t}
 \quad\text{on }\partial\Omega,
\]
so taking the scalar product with the preceding unit normal we get
\[
 (\partial_{\nu_\tau}w_{h,\tau,t})\circ\Phi_\tau
 =\frac{|(D\Phi_\tau)^{-T}\nu|^2}{|(D\Phi_\tau)^{-T}\nu|}
       \partial_\nu v_{h,\tau,t}
 =|(D\Phi_\tau)^{-T}\nu|\,\partial_\nu v_{h,\tau,t}.
\]
Note that the factor on the right side tends uniformly to $1$. With $w=R(t)u$, the
trace estimate yields
\[
 \|(\partial_{\nu_\tau}w_{h,\tau,t})\circ\Phi_\tau -\partial_\nu w\|_{L^2(\partial\Omega)}
 \le C\|v_{h,\tau,t}-w\|_{H^2(\Omega)}+C\bigl\|| (D\Phi_\tau)^{-T}\nu|-1\bigr\|_{L^\infty(\partial\Omega)}
                  \|w\|_{H^2(\Omega)}.
\]
Taking the supremum over $-h\le\tau\le0$ and using
\eqref{eq:h2-convergence} proves the assertion.
\end{proof}
We are ready now to prove Theorem~\ref{thm:comparison}.
\begin{proof}[Proof of Theorem~\ref{thm:comparison}]

Fix $h>0$. Since $r>s$, Lemma~\ref{lem:uniform} implies $E_\Omega(u_h)<\infty$ and $E_{\Omega_{-h}}(u_h)<\infty$. Thus \eqref{eq:balakrishnan-energy} applies to $u_h$ on both domains $\Omega$ and
$\Omega_{-h}$.
%For $D\in\{\Omega,\Omega_{-h}\}$, Lemma~\ref{lem:uniform} gives
%\[
% \|(-\Delta|_D)^{r/2}u_h\|_{L^2(D)}<\infty.
%\]
%Since $r>s$ and $\lambda_j(D)\ge\lambda_1(D)>0$, we obtain
%\begin{align*}
% E_D(u_h)
% &=\frac12\sum_{j=1}^\infty
%   \lambda_j(D)^s
%   |\langle u_h,\varphi_j^D\rangle_{L^2(D)}|^2\\
% &\le\frac{\lambda_1(D)^{s-r}}{2}
%   \sum_{j=1}^\infty
%   \lambda_j(D)^r
%   |\langle u_h,\varphi_j^D\rangle_{L^2(D)}|^2\\
% &=\frac{\lambda_1(D)^{s-r}}{2}
%   \|(-\Delta|_D)^{r/2}u_h\|_{L^2(D)}^2
% <\infty.
%\end{align*}
%Thus $E_\Omega(u_h)$ and $E_{\Omega_{-h}}(u_h)$ are finite,
%and \eqref{eq:balakrishnan-energy} applies to $u_h$
%on both domains.
Moreover, since its support lies in $\overline{\Omega_{-h}}$ and $\Omega_{-h}\subset \Omega$, the
$L^2$ norms are equal, namely, $\|u_h\|_{L^2(\Omega_{-h})}=\|u_h\|_{L^2(\Omega)}$. We extend $R_{\Omega_{-h}}(t)u_h$ by zero to $\Omega$ and take all scalar products below in $L^2(\Omega)$. For
$0<\varepsilon<M$, subtraction gives the explicit cancellation
\begin{align*}
\frac{c_s}{2} \int_\varepsilon^M t^{s-1}
   \bigl(\|u_h\|_2^2-t\langle u_h,R_\Omega(t)u_h\rangle\bigr)\,dt-\frac{c_s}{2}\int_\varepsilon^M t^{s-1}
   \bigl(\|u_h\|_2^2&-t\langle u_h,R_{\Omega_{-h}}(t)u_h\rangle\bigr)\,dt\\
 &=-\frac{c_s}{2}\int_\varepsilon^M t^s
   \langle u_h,[R_\Omega(t)-R_{\Omega_{-h}}(t)]u_h\rangle\,dt.
\end{align*}
The two integrands on the left are nonnegative and integrable on
$(0,\infty)$ by \eqref{eq:balakrishnan-energy}. Their sum therefore
dominates the absolute value of their difference. Taking
$\varepsilon\downarrow0$ and $M\to\infty$ we get
\begin{equation}\label{eq:energy-difference}
 E_\Omega(u_h)-E_{\Omega_{-h}}(u_h)
 =-\frac{c_s}{2}\int_0^\infty t^s
 \ip{u_h}{[R_\Omega(t)-R_{\Omega_{-h}}(t)]u_h}\,dt.
\end{equation}
Here $h$ and the source $u_h$ remain fixed while $\tau$ varies.
For fixed $t$, Lemma~\ref{lem:hadamard}, with source $u_h$ kept
fixed and $\tau$ varying from $-h$ to $0$, yields the exact identity
\begin{equation}\label{eq:exact-defect}
 \begin{split}
 E_\Omega(u_h)-E_{\Omega_{-h}}(u_h)
 =-\frac{c_s}{2}\int_0^\infty t^s\int_{-h}^0
 \int_{\partial\Omega_\tau}
 (X\cdot\nu_\tau)|\partial_{\nu_\tau}w_{h,\tau,t}|^2
 \,d\sigma_\tau\,d\tau\,dt.
 \end{split}
\end{equation}
Note that the nesting condition \eqref{eq:nesting} implies
$X\cdot\nu_\tau\ge0$ on $\partial\Omega_\tau$.
Indeed, for $z\in\partial\Omega_\tau$ and $\varepsilon>0$ enough,
$\Phi_{-\varepsilon}(z)\in\overline{\Omega_{\tau-\varepsilon}}
\subset\overline{\Omega_\tau}$. If $\rho_\tau$ is the signed distance,
positive outside $\Omega_\tau$, then
$\rho_\tau(\Phi_{-\varepsilon}(z))\le0=\rho_\tau(z)$.
Its right derivative at $\varepsilon=0$ is
$-\nabla\rho_\tau(z)\cdot X(z)=-\nu_\tau(z)\cdot X(z)\le0$.
The integrand in \eqref{eq:exact-defect} is therefore nonnegative,
so we can apply Tonelli's theorem. Let
\[
 H_{h,\tau}(t)=\int_{\partial\Omega_\tau}
 (X\cdot\nu_\tau)|\partial_{\nu_\tau}w_{h,\tau,t}|^2\,d\sigma_\tau.
\]
For $z\in\partial\Omega$, the surface change-of-variables formula gives
\[
 d\sigma_\tau(\Phi_\tau(z))
 =J_\tau(z)|(D\Phi_\tau(z))^{-T}\nu(z)|\,d\sigma(z).
\]
As $\tau\to0$, this factor tends to $1$ and $X(\Phi_\tau(z))\cdot\nu_\tau(\Phi_\tau(z))
 \to X(z)\cdot\nu(z)$, both uniformly for $z\in\partial\Omega$. 
 
 For each $t>0$, Lemma~\ref{lem:uniform} gives
\[
 \sup_{-h\le\tau\le0}
 \|(\partial_{\nu_\tau}w_{h,\tau,t})\circ\Phi_\tau-\partial_\nu R(t)u\|_{L^2(\partial\Omega)}
 \to 0
 \qquad\text{as }h\downarrow0.
\]
Since
\[
 \|(\partial_{\nu_\tau}w_{h,\tau,t})\circ\Phi_\tau\|_{L^2(\partial\Omega)}
 \le \|\partial_\nu R(t)u\|_{L^2(\partial\Omega)}
    +\|(\partial_{\nu_\tau}w_{h,\tau,t})\circ\Phi_\tau-\partial_\nu R(t)u\|_{L^2(\partial\Omega)},
\]
the norms $\|(\partial_{\nu_\tau}w_{h,\tau,t})\circ\Phi_\tau\|_{L^2(\partial\Omega)}$
are uniformly bounded. Next, take
\[
 m_\tau(z)
 =\bigl[X(\Phi_\tau(z))\cdot\nu_\tau(\Phi_\tau(z))\bigr]\,
   J_\tau(z)|(D\Phi_\tau(z))^{-T}\nu(z)|.
\]
The surface change of variables then gives
\[
 H_{h,\tau}(t)
 =\int_{\partial\Omega}m_\tau|(\partial_{\nu_\tau}w_{h,\tau,t})\circ\Phi_\tau|^2\,d\sigma.
\]
Moreover, we have $m_0=X\cdot\nu$ and, for $|h|$ small enough, both 
$\sup_{-h\le\tau\le0}\|m_\tau-m_0\|_{L^\infty(\partial\Omega)}\to 0$ and $\sup_{-h\le\tau\le0}
 \|m_\tau\|_{L^\infty(\partial\Omega)}\le C$. Thus, applying the Cauchy--Schwarz inequality, we obtain
\begin{equation*}
\begin{split}
 \Bigl|H_{h,\tau}(t)&-\int_{\partial\Omega}m_0|\partial_\nu R(t)u|^2\,d\sigma\Bigr|\\
 &\le\|m_\tau\|_{L^\infty(\partial\Omega)}
 \bigl\||(\partial_{\nu_\tau}w_{h,\tau,t})\circ\Phi_\tau|^2-|\partial_\nu R(t)u|^2\bigr\|_{L^1(\partial\Omega)}+\|m_\tau-m_0\|_{L^\infty(\partial\Omega)} \|\partial_\nu R(t)u\|_{L^2(\partial\Omega)}^2\\
 &\le C\Bigl(\|(\partial_{\nu_\tau}w_{h,\tau,t})\circ\Phi_\tau\|_{L^2(\partial\Omega)}
       +\|\partial_\nu R(t)u\|_{L^2(\partial\Omega)}\Bigr)\|(\partial_{\nu_\tau}w_{h,\tau,t})\circ\Phi_\tau-\partial_\nu R(t)u\|_{L^2(\partial\Omega)}\\
 &\quad+\|m_\tau-m_0\|_{L^\infty(\partial\Omega)}
 \|\partial_\nu R(t)u\|_{L^2(\partial\Omega)}^2.
 \end{split}
\end{equation*}
Taking the supremum over $-h\le\tau\le0$, both terms
on the right tend to zero. Hence
\begin{equation}\label{eq:fixed-t-limit}
 \sup_{-h\le\tau\le0}
 \left|H_{h,\tau}(t)
 -\int_{\partial\Omega}(X\cdot\nu)
       |\partial_\nu R(t)u|^2\,d\sigma
 \right|
 \to 0
 \qquad\text{as }h\downarrow0.
\end{equation}  
By \eqref{eq:majorant} and \eqref{eq:uniform-source},
\begin{equation}\label{eq:uniform-majorant}
 t^s|H_{h,\tau}(t)|
 \le C\norm{\lap{\Omega}^{\frac{r}{2}}u}_2^2\times
 \begin{cases}
 t^s&\quad 0<t\le1,\\
 t^{s-r-\frac{1}{2}+\delta}&\quad t\ge1.
 \end{cases}
\end{equation}
The substitution $\tau=-h\theta$ makes the interval of integration
independent of $h$, say,
\[
 \frac{E_\Omega(u_h)-E_{\Omega_{-h}}(u_h)}h
 =-\frac{c_s}{2}\int_0^\infty\int_0^1
             t^sH_{h,-h\theta}(t)\,d\theta\,dt.
\]
For each $t>0$ and $0\le\theta\le1$, \eqref{eq:fixed-t-limit} gives
\[
 t^sH_{h,-h\theta}(t)\to
 t^s\int_{\partial\Omega}(X\cdot\nu)|\partial_\nu R(t)u|^2\,d\sigma,
\]
and $|t^sH_{h,-h\theta}(t)|$ satisfies the bound \eqref{eq:uniform-majorant} whose 
right side is in $L^1(0,\infty)$. Thus, dominated convergence, followed by Fubini, gives
\begin{align*}
 \lim_{h\downarrow0}\frac{E_\Omega(u_h)-E_{\Omega_{-h}}(u_h)}h
 &=-\frac{c_s}{2}\int_0^\infty t^s
       \int_{\partial\Omega}(X\cdot\nu)|\partial_\nu R(t)u|^2\,d\sigma\,dt\\
 &=-\frac12\int_{\partial\Omega}(X\cdot\nu)\mathcal B_s[u]\,d\sigma.
\end{align*}
\end{proof}

\begin{remark}
For each fixed $h>0$, the same function $u_h$ is used on
$\Omega_{-h}\subset\Omega$. Since $X\cdot\nu_\tau\ge0$, for each $t>0$, Lemma~\ref{lem:hadamard}
gives, 
\[
 \langle u_h,[R_\Omega(t)-R_{\Omega_{-h}}(t)]u_h\rangle
 =\int_{-h}^0\int_{\partial\Omega_\tau}
       (X\cdot\nu_\tau)|\partial_{\nu_\tau}w_{h,\tau,t}|^2
       \,d\sigma_\tau\,d\tau\ge0.
\]
Hence, \eqref{eq:energy-difference} produces $E_\Omega(u_h)-E_{\Omega_{-h}}(u_h)\le0$. Therefore, enlarging the domain decreases the spectral energy of the fixed function $u_h$.
\end{remark}

\section{Semilinear equations and the spectral Pohozaev form}\label{sec:semilinear}

Let $f:\R\to\R$ be locally Lipschitz and let
$F(t)=\int_0^t f(\xi)\,d\xi$. A bounded weak solution of
\begin{equation}\label{eqq}
\lap{\Omega}^su=f(u)
\end{equation}
is a function $u\in D(\lap{\Omega}^{\frac{s}{2}})\cap L^\infty(\Omega)$
such that
\begin{equation}\label{eq:weak}
 \ip{\lap{\Omega}^{\frac{s}{2}}u}{\lap{\Omega}^{\frac{s}{2}}\phi}=\int_\Omega f(u)\phi\dd
 \qquad\text{for every }\phi\in D(\lap{\Omega}^{\frac{s}{2}}).
\end{equation}
Testing the equation with $\phi=\varphi_j$, $j\in\mathbb{N}$; shows that $u\in D(\lap{\Omega}^{s})$ and \eqref{eqq} holds in $L^2(\Omega)$.
%\begin{remark}
%Put $g=f(u)$. Since $u$ is bounded and $\Omega$ has finite measure,
%$g\in L^2(\Omega)$. Write $u_j=\langle u,\varphi_j\rangle$ and
%$g_j=\langle g,\varphi_j\rangle$. Taking $\phi=\varphi_j$ in
%\eqref{eq:weak} gives
%\[
% \lambda_j^s u_j=g_j,\qquad
% \sum_j\lambda_j^{2s}u_j^2=\sum_jg_j^2=\|g\|_2^2<\infty.
%\]
%Thus $u\in D(\lap{\Omega}^s)$, and its spectral expansion satisfies
%$\lap{\Omega}^su=\sum_jg_j\varphi_j=g$ in $L^2(\Omega)$.
%\end{remark}
\begin{lemma}\label{lem:bootstrap}
For every $0\le q<1/2$, a bounded weak solution satisfies
\[
 f(u)\in H^q(\Omega)=D(\lap{\Omega}^{\frac{q}{2}}),\qquad
 u\in D(\lap{\Omega}^{s+\frac{q}{2}}).
\]
Consequently, for every $\frac12<r<\min\{2s+\tfrac12,\tfrac32\}$, we have 
\[
 u\in D(\lap{\Omega}^{\frac{r}{2}})\quad\text{and}\quad\widetilde u\in H^r(\R^N).
\]
In particular, the hypotheses of Theorem~\ref{thm:comparison} can be
satisfied for every $0<s<1$.
\end{lemma}
%\begin{remark} When $2s+q\le2$, \eqref{eq:sobolev-domains} identifies the
%corresponding Sobolev space and its boundary condition. If $2s+q>2$,
%the assertion above remains a spectral inclusion.
%\end{remark}
\begin{proof}
Fix $0\le q<1/2$. Note that the starting regularity is $u\in D(\lap{\Omega}^{\frac{s}{2}})\cap L^\infty(\Omega)$ and $f(u)\in L^2(\Omega)$, which in turn implies $u\in D(\lap{\Omega}^s)$. The case $q=0$ follows already. Since $\min\{q,2s\}/2\le s$, we have
\[
 u\in D(\lap{\Omega}^s)
 \subset D(\lap{\Omega}^{\min\{q,2s\}/2})
 =H^{\min\{q,2s\}}(\Omega),
\]
where the last equality follows from \eqref{eq:sobolev-domains},
because $\min\{q,2s\}<1/2$.
For $0<t<1$, the Gagliardo seminorm and a Lipschitz constant of $f$
on the bounded range of $u$ give
\[
 [f(u)]_{H^t(\Omega)}\le L[u]_{H^t(\Omega)}.
\]
Take $t_0=0$ and $t_{m+1}\!=\!\min\{q,t_m+2s\}$. If
$f(u)\in H^{t_m}\!=\!D(\lap{\Omega}^{\frac{t_m}{2}})$, then
$u\in D(\lap{\Omega}^{s+\frac{t_m}{2}})\subset H^{t_{m+1}}$.
Composition thus yields $f(u)\in H^{t_{m+1}}$.
Hence $t_m=\min\{q,2ms\}=q$ for $m\ge q/(2s)$. Next, let us take $\frac12<r<\min\{2s+\frac12,\frac32\}$.
Since $r-2s<1/2$, we can choose $\max\{0,r-2s\}<q<\frac12$. The preceding argument gives
$u\in D(\lap{\Omega}^{s+q/2})$.
Moreover, as $r<2s+q$, we have $u\in D(\lap{\Omega}^{\frac{r}{2}})$.
Finally, $1/2<r<3/2$, so \eqref{eq:zero-extension} yields
\[
 \|\widetilde u\|_{H^r(\R^N)}
 \le C\|\lap{\Omega}^{r/2}u\|_{L^2(\Omega)}
 <\infty.
\]
Note that, since $q<1/2$, no boundary condition on $f(u)$, and hence no
assumption $f(0)=0$, is used.
\end{proof}
The next result ensures that the spectral remainder vanishes as $h\downarrow0$.
\begin{proposition}\label{prop:remainder}
Let $u$ be a bounded weak solution to equation \eqref{eqq}, let $u_h$ be given in 
\eqref{eq:transport} and choose $0<\varepsilon<\min\{s,1-s,1/2\}$ and $r=s+1/2+\varepsilon$. Then,
\begin{equation}\label{eq:exact-quadratic}
 E_\Omega(u_h)-E_\Omega(u)
 =\int_\Omega f(u)(u_h-u)\dd+\mathcal R_h.
\end{equation}
Moreover,
\begin{equation}\label{eq:remainder}
 \mathcal R_h:=\frac12\norm{\lap{\Omega}^{\frac{s}{2}}(u_h-u)}_2^2
 \le Ch^{1+2\varepsilon}\norm{\widetilde u}_{H^r(\R^N)}^2=o(h).
\end{equation}

\end{proposition}

\begin{proof}
It is easy to see that
\[
 E_\Omega(u_h)-E_\Omega(u)
 =\ip{\lap{\Omega}^{\frac{s}{2}}u}{\lap{\Omega}^{\frac{s}{2}}(u_h-u)}
   +\frac12\norm{\lap{\Omega}^{\frac{s}{2}}(u_h-u)}_2^2.
\]
Hence, \eqref{eq:weak}, with the admissible test $u_h-u$, proves
\eqref{eq:exact-quadratic}. To prove \eqref{eq:remainder} we argue as follows. For a smooth 
compactly supported $v$, the fundamental theorem of calculus gives
\begin{equation}\label{ses}
 v\circ\Phi_h-v=\int_0^h(X\cdot\nabla v)\circ\Phi_\tau\,d\tau.
\end{equation}

Take $0\le a<1$ and $T_hv=v\circ\Phi_h-v$. Composition bounds on Sobolev 
spaces (cf. \cite[\S 3]{McLean}) and \eqref{ses} give $\|T_h\|_{H^a(\R^N)\to H^a(\R^N)}\le C$
and $\|T_h\|_{H^{a+1}(\R^N)\to H^a(\R^N)}\le C|h|$. For $0<\alpha<1$,
Hilbert interpolation %(cf. \cite[\S B]{McLean}) 
gives 
$[H^a(\R^N),H^{a+1}(\R^N)]_\alpha=H^{a+\alpha}(\R^N)$ and 
\[\|T_h\|_{H^{a+\alpha}(\R^N)\to H^a(\R^N)}
 \le C\|T_h\|_{H^a(\R^N)\to H^a(\R^N)}^{1-\alpha}
        \|T_h\|_{H^{a+1}(\R^N)\to H^a(\R^N)}^{\alpha}\le C|h|^\alpha.\]
By density of $C_c^\infty(\R^N)$ we extend the estimate to
$v\in H^{a+\alpha}(\R^N)$, so 
\begin{equation}\label{eq:flow-interpolation}
 \|v\circ\Phi_h-v\|_{H^a(\R^N)}
 \le C|h|^\alpha\|v\|_{H^{a+\alpha}(\R^N)}.
\end{equation}
By Lemma~\ref{lem:bootstrap} and the choice of $\varepsilon$,
we have $\widetilde u\in H^r(\R^N)$.
Since $0<r-s=1/2+\varepsilon<1$, we may apply
\eqref{eq:flow-interpolation} with $a=s$, $\alpha=r-s$
and $v=\widetilde u$. Thus, from 
\eqref{eq:form-comparison} we conclude
\[
 \mathcal R_h\le C\|\widetilde u\circ\Phi_h-\widetilde u\|_{H^s}^2
 \le Ch^{1+2\varepsilon}\|\widetilde u\|_{H^r}^2=o(h).
\]
\end{proof}
We are ready now to prove the Pohozaev identity.
\begin{theorem}\label{thm:pohozaev}
Let $\Omega\subset\R^N$ be a bounded $C^2$ domain. Then, every bounded weak solution to \eqref{eqq} satisfies
\begin{equation}\label{eq:pohozaev}
 N\int_\Omega F(u)\dd-\frac{N-2s}{2}\int_\Omega uf(u)\dd
 =\frac12\int_{\partial\Omega}(x\cdot\nu)\mathcal B_s[u]\ds.
\end{equation}
\end{theorem}

\begin{proof}
First we prove \eqref{eq:pohozaev} for star-shaped domains. As in Corollary~\ref{cor:dilation}, let
$X\in C_c^\infty(\R^N;\R^N)$ satisfy $X(x)=x$
in a neighborhood of $\overline\Omega$.
Its flow there is $\Phi_h(x)=e^hx$, so $u_h(x)=\widetilde u(e^hx)$ and $\Omega_{-h}=e^{-h}\Omega$.
Take $r$ as in Proposition~\ref{prop:remainder} and choose
$1/2<\beta<\min\{r,1\}$. Then, \eqref{eq:flow-interpolation},
with $a=0$ and $\alpha=\beta$, gives
\[\|u_h-u\|_{L^2(\Omega)}^2=\|u_h-\tilde{u}\|_{L^2(\Omega)}^2\le \|u_h-\tilde{u}\|_{L^2(\R^N)}^2\le Ch^{2\beta}\|\widetilde u\|_{H^\beta(\R^N)}^2=o(h).\]
Hence, if $L$ is a Lipschitz constant of $f$ on an interval
containing the ranges of $u$ and $u_h$, we get
\[
 \left|\int_\Omega
 [F(u_h)-F(u)-f(u)(u_h-u)]\dd\right|
 \le\frac L2\norm{u_h-u}_2^2=o(h).
\]
Since $F(0)=0$ and $\supp u_h\subset e^{-h}\overline{\Omega}\subset\overline{\Omega}$, we also have
\[
 \int_\Omega F(u_h)\dd=e^{-Nh}\int_\Omega F(u)\dd.
\]
Consequently,
\[
 \int_\Omega f(u)(u_h-u)\,dx
 =(e^{-Nh}-1)\int_\Omega F(u)\,dx+o(h).
\]
Thus, \eqref{eq:exact-quadratic} and Proposition~\ref{prop:remainder} produces
\begin{equation}\label{eq:fixed-energy-derivative}
 \lim_{h\downarrow0}
 \frac{E_\Omega(u_h)-E_\Omega(u)}h
 =-N\int_\Omega F(u)\dd.
\end{equation}
We now compute the same energy difference using the above geometrical results. The scaling law applies when both the
function and its domain are dilated, whereas the weak equation above uses the fixed domain $\Omega$. Hence, we insert the energy of $u_h$ on $\Omega_{-h}$ to connect these two calculations, namely,
\[
 E_\Omega(u_h)-E_\Omega(u)
 =\bigl[E_{\Omega_{-h}}(u_h)-E_\Omega(u)\bigr]
  +\bigl[E_\Omega(u_h)-E_{\Omega_{-h}}(u_h)\bigr].
\]
The first difference on the right can be computed by scaling. The normalized eigenfunctions 
and eigenvalues on $\Omega_{-h}$ are $\varphi_{j,h}(x)=e^{\frac{Nh}{2}}\varphi_j(e^hx)$ and 
$\lambda_{j,h}=e^{2h}\lambda_j$. Moreover, $u_{j,h}=\langle u_h,\varphi_{j,h}\rangle_{L^2(\Omega_h)}=e^{-\frac{Nh}{2}}u_j$.
Hence
\[
 E_{\Omega_{-h}}(u_h)
 =\frac12\sum_j(e^{2h}\lambda_j)^s\left(e^{-\frac{Nh}{2}}u_j\right)^2
 =e^{(2s-N)h}E_\Omega(u).
\]
For the second difference on the right,
we use Corollary \ref{cor:dilation} which supplies the boundary term. 
Combining the two limits gives
\[
 \lim_{h\downarrow0}
 \frac{E_\Omega(u_h)-E_\Omega(u)}h
 =(2s-N)E_\Omega(u)
 -\frac12\int_{\partial\Omega}(x\cdot\nu)\mathcal B_s[u]\ds.
\]
We conclude by using \eqref{eq:fixed-energy-derivative} and
$2E_\Omega(u)=\int_\Omega uf(u)\dd$.
\end{proof}
To prove the result without the star-shaped assumption, we first establish the connection
with the formulation of \cite{BBGT}.
\begin{lemma}\label{lem:divided}
Let $v=\sum_{j=1}^m v_j\varphi_j$ be a finite linear combination
of Dirichlet eigenfunctions in $\Omega$ and set
\[
 B_{jk}=\int_{\partial\Omega}(x\cdot\nu)
          \partial_\nu\varphi_j\partial_\nu\varphi_k\ds
 \qquad\text{and}\qquad
 P^{(s)}_{jk}=
 \begin{cases}
 \dfrac{\lambda_j^s-\lambda_k^s}{\lambda_j-\lambda_k}&\qquad\text{if}\ \lambda_j\ne\lambda_k,\\[10pt]
 s\lambda_j^{s-1}&\qquad \text{if}\ \lambda_j=\lambda_k.
 \end{cases}
\]
Then
\begin{align}
 \int_{\partial\Omega}(x\cdot\nu)\mathcal B_s[v]\ds
 &=\sum_{j,k=1}^m P^{(s)}_{jk}B_{jk}v_jv_k,\label{eq:matrix}\\
 \frac12\int_{\partial\Omega}(x\cdot\nu)\mathcal B_s[v]\ds&=\frac{2s-N}{2}\ip{v}{\lap{\Omega}^sv}
 -\int_\Omega(x\cdot\nabla v)\lap{\Omega}^sv\dd.
 \label{eq:finite-pohozaev}
\end{align}
\end{lemma}

\begin{proof}
Subtracting the representations \eqref{eq:cs} for $\lambda_j^s$
and $\lambda_k^s$ gives
\begin{equation}\label{eq:divided-integral}
 c_s\int_0^\infty
 \frac{t^s}{(\lambda_j+t)(\lambda_k+t)}\,dt=P^{(s)}_{jk}.
\end{equation}
For $\lambda_j=\lambda_k$, differentiation of \eqref{eq:cs} gives the result. Since $v$ is a finite sum of eigenfunctions, the spectral
representation of the resolvent gives
\[
 R(t)v=\sum_{j=1}^m\frac{v_j}{\lambda_j+t}\varphi_j\qquad\text{and}\qquad
 |\partial_\nu R(t)v|^2
 =\sum_{j,k=1}^m
   \frac{v_jv_k\,\partial_\nu\varphi_j\partial_\nu\varphi_k}
        {(\lambda_j+t)(\lambda_k+t)}.
\]
Note that, since $\partial_\nu\varphi_j,\partial_\nu\varphi_k
\in L^2(\partial\Omega)$, their product belongs to
$L^1(\partial\Omega)$ by Cauchy--Schwarz. Thus
\begin{align*}
 \int_{\partial\Omega}(x\cdot\nu)\mathcal B_s[v]\,d\sigma
 &=\sum_{j,k=1}^m v_jv_k
   \left(c_s\int_0^\infty\frac{t^s}{(\lambda_j+t)(\lambda_k+t)}\,dt\right)
   \int_{\partial\Omega}(x\cdot\nu)
        \partial_\nu\varphi_j\partial_\nu\varphi_k\,d\sigma\\
 &=\sum_{j,k=1}^m P^{(s)}_{jk}B_{jk}v_jv_k,
\end{align*}
which is \eqref{eq:matrix}. To prove \eqref{eq:finite-pohozaev}, set
\[M_{jk}=\int_\Omega(x\cdot\nabla\varphi_j)\varphi_k\dd.\]
Integration by parts gives $M_{jk}+M_{kj}=-N\delta_{jk}$. Next, the identity $-\Delta(x\cdot\nabla\varphi_j)=\lambda_j(x\cdot\nabla\varphi_j)+2\lambda_j\varphi_j$, produces
\begin{align*}
 \lambda_jM_{jk}+2\lambda_j\delta_{jk}
 &=\int_\Omega[-\Delta(x\cdot\nabla\varphi_j)]
                   \varphi_k\dd=\int_\Omega\nabla(x\cdot\nabla\varphi_j)
                   \cdot\nabla\varphi_k\dd\\
 &=\int_\Omega(x\cdot\nabla\varphi_j)
                   (-\Delta\varphi_k)\dd
   +\int_{\partial\Omega}(x\cdot\nabla\varphi_j)
                   \partial_\nu\varphi_k\ds=\lambda_kM_{jk}
   +\int_{\partial\Omega}(x\cdot\nu)
       \partial_\nu\varphi_j\,\partial_\nu\varphi_k\ds\\
 &=\lambda_kM_{jk}+B_{jk}.
\end{align*}
From where we get $B_{jk}=(\lambda_j-\lambda_k)M_{jk}+2\lambda_j\delta_{jk}$. Then,
\begin{align*}
 2\int_\Omega(x\cdot\nabla v)\lap{\Omega}^sv\,dx
 &=\sum_{j,k}(\lambda_k^sM_{jk}+\lambda_j^sM_{kj})v_jv_k\\
 &=\sum_{j,k}(\lambda_k^s-\lambda_j^s)M_{jk}v_jv_k
       -N\sum_j\lambda_j^sv_j^2\\
 &=-\sum_{j,k}P^{(s)}_{jk}B_{jk}v_jv_k
       +(2s-N)\sum_j\lambda_j^sv_j^2.
\end{align*}
Taking in mind \eqref{eq:matrix} we conclude \eqref{eq:finite-pohozaev}.
\end{proof}

\begin{proof}[Proof of Theorem~\ref{thm:pohozaev} on general domains]
Choose $0<q<1/2$ and $r$ such that
\begin{equation}\label{eq:dual-exponents}
 \max\{s+1/2,1-q\}<r<\min\{2s+q,3/2\}.
\end{equation}
This is possible for any $0<s<1$ since taking $\max\{0,\tfrac12-s\}<q<\tfrac12$ the interval for $r$ in \eqref{eq:dual-exponents} is nonempty. We apply \eqref{eq:finite-pohozaev} to spectral truncations and then
identify its volume term. Let $g=f(u)$ and
\[
 u_m=\sum_{j\le m}u_j\varphi_j\qquad\text{and}\qquad
 g_m=\lap{\Omega}^su_m=\sum_{j\le m}g_j\varphi_j.
\]
Plainly $\lambda_j^su_j=g_j$. Since, because of  Lemma \ref{lem:bootstrap}, we have $g=f(u)\in D\bigl((-\Delta|_\Omega)^{\frac{q}{2}}\bigr)$ and, by \eqref{eq:sobolev-domains},  $D\bigl((-\Delta|_\Omega)^{\frac{q}{2}}\bigr)=H^q(\Omega)$, we get
\[
 \|g_m-g\|_{H^q(\Omega)}^2
 \le C \|\lap{\Omega}^{\frac{q}{2}}(g_m-g)\|_2^2
 =C \sum_{j>m}\lambda_j^q |g_j|^2\to 0.\]
 Note that, as $q<1/2$, no boundary condition is needed for $g=f(u)$. Thus, by \cite[Theorem 3.33]{McLean}, we get 
\[
 \|\widetilde g_m-\widetilde g\|_{H^q(\R^N)}
 \le C\|g_m-g\|_{H^q(\Omega)}
 \to0.
\]
On the other hand, since $r<2s+q$, we also have
\[
  \|\lap{\Omega}^{\frac{r}{2}}(u_m-u)\|_2^2
 =\sum_{j>m}\lambda_j^r |u_j|^2\leq\lambda_1^{r-2s-q}\sum_{j>m}\lambda_j^q |g_j|^2\to 0.
\]
Then, since $1/2<r<3/2$, by \eqref{eq:zero-extension} we conclude
\[
 \widetilde u_m\to\widetilde u\text{ in }H^r(\R^N),\qquad
 \widetilde g_m\to\widetilde g\text{ in }H^q(\R^N).
\]
Let $X$ be smooth, compactly supported, and equal to $x$ near
$\overline\Omega$. Since $r+q>1$, differentiation,
the inclusion $H^{r-1}(\R^N)\subset H^{-q}(\R^N)$ and
multiplication by smooth functions %(cf. \cite[\S 3]{McLean}) 
give 
\[
 \|X\cdot\nabla v\|_{H^{-q}}
 \le C\|X\cdot\nabla v\|_{H^{r-1}}\le C\|v\|_{H^r}.
\]
Since $H^{-q}(\R^N)$ is the dual of $H^q(\R^N)$,
the distribution $X\cdot\nabla\widetilde u\in H^{-q}(\R^N)$
defines a continuous linear functional on $H^q(\R^N)$.
We denote its value at $\widetilde g\in H^q(\R^N)$ by
$\langle\widetilde g,X\cdot\nabla\widetilde u\rangle$.
This pairing satisfies
\[
 \big|\langle\widetilde g,X\cdot\nabla\widetilde u\rangle\big|
 \le \|\widetilde g\|_{H^q(\R^N)}\|X\cdot\nabla\widetilde u\|_{H^{-q}(\R^N)}\le C\|\widetilde g\|_{H^q(\R^N)}
        \|\widetilde u\|_{H^r(\R^N)}.
\]

Since $u_m\in H_0^1(\Omega)$, its zero extension satisfies $\widetilde u_m\in H^1(\R^N)$ and $\nabla\widetilde u_m=\widetilde{\nabla u_m}$. Consequently, $X\cdot\nabla\widetilde u_m\in L^2(\R^N)$.
This, together with $\widetilde g_m\in L^2(\R^N)$, allows us
to write the duality pairing as
\[
 \langle\widetilde g_m,X\cdot\nabla\widetilde u_m\rangle=\int_{\R^N}\widetilde g_m(X\cdot\nabla\widetilde u_m)\,dx=\int_\Omega g_m(x\cdot\nabla u_m)\,dx,
\]
where the last equality uses $X(x)=x$ on $\Omega$. The truncation error in
the pairing is bounded by
\[
\big|\langle\widetilde g_m,X\cdot\nabla\widetilde u_m\rangle-\langle\widetilde g,X\cdot\nabla\widetilde u\rangle\big|\\
\le C\|\widetilde g_m-\widetilde g\|_{H^q}\|\widetilde u_m\|_{H^r}+C\|\widetilde g\|_{H^q}
\|\widetilde u_m-\widetilde u\|_{H^r}\to0,
\]
as $m\to\infty$. Consequently,
\begin{equation}\label{eq:dual-limit}
 \int_\Omega g_m(x\cdot\nabla u_m)\dd
 \longrightarrow
 \ip{\widetilde{f(u)}}{x\cdot\nabla\widetilde u}.
\end{equation}
To conclude the proof we evaluate this pairing without assuming
$u\in H^1(\Omega)$. Recall that $u_h(x)=\widetilde u(e^h x)$ with $x\in\R^N$.
Choose $1/2<\beta<\min\{r,1\}$. Since $\Omega$ is not
assumed to be star-shaped, $u_h$ need not vanish outside
$\Omega$, and we first estimate its contribution there. Taking $d(x)=\dist(x,\partial\Omega)$, gives
\[
 [\widetilde u]_{H^\beta(\R^N)}^2
 \ge2\int_\Omega |u(x)|^2
       \left(\int_{\Omega^c}|x-y|^{-N-2\beta}\,dy\right)dx.
\]
For $d(x)$ small, choose $z\in\partial\Omega$ with $|x-z|=d(x)$.
The uniform exterior cone at $z$, restricted to distances between
$d(x)$ and $2d(x)$ from $z$, has volume at least $c\,d(x)^N$.
On this set $|x-y|\le3d(x)$; consequently,
\[
 \int_{\Omega^c}|x-y|^{-N-2\beta}\,dy
 \ge c\,d(x)^N(3d(x))^{-N-2\beta}
 \ge c_\beta d(x)^{-2\beta}.
\]
Away from the boundary the weight $d^{-2\beta}$ is bounded.
Thus,
\[
 \int_\Omega\frac{|u(x)|^2}{d(x)^{2\beta}}\,dx
 \le C\|\widetilde u\|_{H^\beta(\R^N)}^2.
\]
For small $h$, the coarea formula gives
\[
 \int_{\{x\in\Omega:d(x)<Ch\}}d(x)^{2\beta}\,dx
 =\int_0^{Ch}\rho^{2\beta}
       \mathcal H^{N-1}(\{x\in\Omega:d(x)=\rho\})\,d\rho
 \le C h^{2\beta+1}.
\]
Cauchy--Schwarz now gives
\[
 \int_{\{x\in\Omega:d(x)<Ch\}}|u|\,dx
 \le\left(\int_\Omega\frac{|u|^2}{d^{2\beta}}\,dx\right)^{1/2}
     \left(\int_{\{x\in\Omega:d(x)<Ch\}}d^{2\beta}\,dx\right)^{1/2}.
\]
Since $\beta+1/2>1$, we conclude
\begin{equation}\label{eq:layer}
 \int_{\{x\in\Omega:d(x)<Ch\}}|u|\dd
 \le C h^{\beta+1/2}\norm{\widetilde u}_{H^\beta}=o(h).
\end{equation}
If $x\notin\Omega$ but $u_h(x)\ne0$, then $y=e^hx\in\Omega$
and
\[
 d(y)\le|y-x|=(1-e^{-h})|y|\le Ch.
\]
Moreover, $|F(t)|\le C|t|$ on $|t|\le\|u\|_\infty$.
Thus, changing variables and using \eqref{eq:layer},
we obtain
\[
 \int_{\Omega^c}|F(u_h)|\,dx
 \le C e^{-Nh}\int_{\{y\in\Omega:\ d(y)<Ch\}}|u(y)|\,dy=o(h).
\]
Since $F(0)=0$, the function $F(\widetilde u)$ vanishes
outside $\Omega$. Hence, the change of variables $y=e^h x$ gives
\[
 \int_{\R^N}F(u_h)\,dx=e^{-Nh}\int_\Omega F(u)\,dx,
 \qquad
 \int_\Omega [F(u_h)-F(u)]\,dx
 =(e^{-Nh}-1)\int_\Omega F(u)\,dx+o(h),
\]
since, by \eqref{eq:layer},  
\[\begin{split}
\left|\int_{\mathbb R^N\setminus\Omega}F(u_h)\,dx\right|&\le \int_{\mathbb R^N\setminus\Omega}|F(u_h)|\,dx=e^{-Nh}
 \int_{\{y\in\Omega:\,e^{-h}y\notin\Omega\}}
 |F(u(y))|\,dy\le C\int_{\{y\in\Omega:\,d(y)<Ch\}}|u(y)|\,dy\\
 &=o(h).
 \end{split}
\]
Since, by \eqref{eq:flow-interpolation} with $a=0$ and $\alpha=\beta$, we have 
$\|u_h-\widetilde u\|_{L^2(\R^N)}^2=O(h^{2\beta})=o(h)$, we get 
\begin{align*}
 \int_\Omega f(u)(u_h-u)\,dx
 &=\int_\Omega [F(u_h)-F(u)]\,dx+O(\|u_h-u\|_{L^2(\Omega)}^2)\\
 &=(e^{-Nh}-1)\int_\Omega F(u)\,dx+o(h).
\end{align*}
Dividing by $h$ yields
\[
 \lim_{h\downarrow0}\int_\Omega f(u)\frac{u_h-u}{h}\,dx
 =-N\int_\Omega F(u)\,dx.
\]
To identify this limit with the pairing in \eqref{eq:dual-limit},
we use $x\cdot\nabla\widetilde u=X\cdot\nabla\widetilde u\in H^{r-1}(\R^N)$,
since $X(x)=x$ on an open set containing $\overline\Omega$.
For every $z\in H^{r-1}(\R^N)$, the Fourier transform gives
\[
 \|z(e^\tau\cdot)\|_{H^{r-1}(\R^N)}^2
 =e^{-N\tau}\int_{\R^N}
   (1+e^{2\tau}|\xi|^2)^{r-1}|\widehat z(\xi)|^2\,d\xi
 \le C\|z\|_{H^{r-1}(\R^N)}^2,
\]
uniformly for $|\tau|$ small.
The convergence $z(e^\tau\cdot)\to z$ in $H^{r-1}(\R^N)$
holds for smooth compactly supported functions and therefore,
by density and this uniform bound, for every
$z\in H^{r-1}(\R^N)$.

Applying the fundamental theorem of calculus to smooth
approximations of $\widetilde u$ in $H^r(\R^N)$, with supports
in a fixed compact set, and passing to the limit, we obtain
\[
 \frac{u_h-\widetilde u}{h}
 =\frac1h\int_0^h
       (x\cdot\nabla\widetilde u)(e^\tau\cdot)\,d\tau.
\]
The continuity established above implies
\[
 \frac{u_h-\widetilde u}{h}
 \longrightarrow x\cdot\nabla\widetilde u
 \quad\text{in }H^{r-1}(\R^N).
\]
Since $r-1>-q$ and $\widetilde{f(u)}\in H^q(\R^N)$,
we conclude that
\[
 \langle\widetilde{f(u)},x\cdot\nabla\widetilde u\rangle=
 \lim_{h\downarrow0}\int_\Omega f(u)\frac{u_h-u}{h}\,dx=-N\int_\Omega F(u)\,dx.
\]
Finally, Lemma~\ref{lem:trace} and Cauchy--Schwarz give directly
\[
 \|\mathcal B_s[u_m]-\mathcal B_s[u]\|_{L^1(\partial\Omega)}
 \le C\bigl(\|\lap{\Omega}^{\frac{r}{2}}u_m\|_2+\|\lap{\Omega}^{\frac{r}{2}}u\|_2\bigr)
             \|\lap{\Omega}^{\frac{r}{2}}(u_m-u)\|_2\to 0.
\]
Since $x\cdot\nu$ is bounded on $\partial\Omega$, this also proves
convergence of the boundary integrals in \eqref{eq:finite-pohozaev}.
The remaining energy term satisfies
\[
 \langle u_m,\lap{\Omega}^su_m\rangle
 =\sum_{j\le m}\lambda_j^su_j^2
 \longrightarrow\|\lap{\Omega}^{\frac{s}{2}}u\|_2^2
 =\int_\Omega uf(u)\,dx,
\]
where the last equality follows by testing \eqref{eq:weak} with $u$.
Thus the volume pairing, the boundary integral and the energy term
all converge. Passing to the limit in \eqref{eq:finite-pohozaev} we conclude
\[
 \frac{2s-N}{2}\int_\Omega uf(u)\,dx+N\int_\Omega F(u)\,dx
 =\frac12\int_{\partial\Omega}(x\cdot\nu)\mathcal B_s[u]\,d\sigma.
\]
\end{proof}

\section{An alternative proof using the $s$-harmonic extension}\label{sec:extension}

We recall now the Pohozaev identity for the spectral fractional Laplacian 
that involves the $s$-harmonic extension in the boundary term. We prove
Theorem~\ref{thm:pohozaev} by identifying this boundary term with
\eqref{eq:density}. The identification is an equality of
$L^1(\partial\Omega)$ functions, not merely an equality after
integration against $x\cdot\nu$. Since the extension technique is nowadays 
a well known technique we briefly recall the related main functional tools.

Let us take $\mathcal C=\Omega\times(0,\infty)$ and $\kappa_s=2^{2s-1}\frac{\Gamma(s)}{\Gamma(1-s)}$. The $s$-harmonic extension is defined as (cf. \cite{BCDS, Cabre2010, CDDS, StingaTorrea})
\begin{equation}\label{eq:extension-series}
 U(x,y)= E_s[u](x,y)=\sum_j u_j\varphi_j(x)\psi_{\lambda_j}(y)
 \qquad\text{where}\qquad
 \psi_\lambda(y)=\frac{2^{1-s}}{\Gamma(s)}
 (\sqrt\lambda y)^s K_s(\sqrt\lambda y),
\end{equation}
and $K_s$ is the modified Bessel function. The function $\psi_\lambda$ is such that 
\begin{equation}\label{eq:profile}
 (y^{1-2s}\psi_\lambda')'=\lambda y^{1-2s}\psi_\lambda,\quad
 \psi_\lambda(0)=1,\quad \psi_\lambda(\infty)=0,\quad
 -\lim_{y\downarrow0}\kappa_s y^{1-2s}\psi_\lambda'=\lambda^s.
\end{equation}
The key point of the extension technique is that it allows us to restate the nonlocal problem in terms of a local elliptic problem. The function $U(x,y)=E_s[u]$ satisfies the problem
\[
 \begin{cases}
\diver(y^{1-2s}\nabla U)=0&\text{in }\mathcal C,\\
 \mkern+95mu U=0&\text{on }\partial\Omega\times(0,\infty),\\
  \mkern+59mu U(\cdot,0)=u&\text{on }\Omega\times\{0\},
 \end{cases}
\]
and
\[-\kappa_s\lim_{y\downarrow0}y^{1-2s}U_y=\lap{\Omega}^su.\]
Integration of
\eqref{eq:profile} against $\psi_\lambda$ gives
\begin{equation}\label{eq:extension-energy}
 \kappa_s\int_{\mathcal C}y^{1-2s}|\nabla U|^2\,dx\,dy
 =\sum_j\lambda_j^su_j^2=2E_\Omega(u).
\end{equation}
The $s$-harmonic extension belongs to the space $\mathcal X_s(\mathcal C)$ defined as the completion of $C_0^\infty(\Omega\times[0,\infty))$ under the norm
\[
 \|V\|_{\mathcal X_s}^2
 =\kappa_s\int_{\mathcal C}y^{1-2s}|\nabla V|^2\,dx\,dy.
\]
The zero lateral condition is encoded in
the completion and $V(\cdot,y)\in H_0^1(\Omega)$ for almost every $y>0$.
The bottom trace extends continuously as (cf. \cite{CDDS}),
\[
 \Tr_0:\mathcal X_s(\mathcal C)\longrightarrow
 D(\lap{\Omega}^{\frac{s}{2}})\qquad\text{and}\qquad
 \|\lap{\Omega}^{\frac{s}{2}}\Tr_0V\|_2^2\le\|V\|_{\mathcal X_s}^2.
\]
Moreover, as it is proved in \cite[Proposition 2.1]{CDDS}, we have 
\begin{equation*}
D(\lap{\Omega}^{\frac{s}{2}})=\left\{ u= \Tr_0U:\ U\in \mathcal{X}_s(\mathcal C)\right\}.
\end{equation*}
For every $u\in D(\lap{\Omega}^{\frac{s}{2}})$, the function
$U= E_s[u]$ in \eqref{eq:extension-series} is the unique minimizer
of $\|V\|_{\mathcal X_s}^2$ over
$\{V\in\mathcal X_s(\mathcal C):\Tr_0V=u\}$, and
\eqref{eq:extension-energy} gives its minimum.

In \cite[Proposition 5.5]{BCDS}, the authors prove a Pohozaev identity for the $s$-harmonic extension in smooth bounded domains, valid for continuous nonlinearities and bounded positive energy solutions. In particular, 
\begin{equation}\label{eq:extension-pohozaev-known}
 N\int_\Omega F(u)\,dx-\frac{N-2s}{2}\int_\Omega uf(u)\,dx
 =\frac{\kappa_s}{2}\int_{\partial\Omega}\int_0^\infty
 y^{1-2s}(x\cdot\nu)|\partial_{\nu_x}U|^2\,dy\,d\sigma.
\end{equation}
%The extension of a bounded trace is bounded: testing its homogeneous interior equation with
%$(U-\|u\|_\infty)_+$ and $(-U-\|u\|_\infty)_+$ gives $\|U\|_\infty\le\|u\|_\infty$.
The proof of \eqref{eq:extension-pohozaev-known} above relies on the identity 
\begin{equation}\label{eq:stress-dilation}
 \operatorname{div}\!\left(
 y^{1-2s}\left[((x,y)\cdot\nabla U)\nabla U
             -\tfrac12(x,y)|\nabla U|^2\right]\right)
 =((x,y)\cdot\nabla U)\diver(y^{1-2s}\nabla U)-\frac{N-2s}{2}y^{1-2s}|\nabla U|^2.
\end{equation}
We prove now the main result of this section.
\begin{proposition}\label{prop:flux-equality}
For $s+1/2<r<3/2$ and $u\in D(\lap{\Omega}^{r/2})$, we have 
\begin{equation}\label{eq:flux-equality}
\kappa_s\int_0^\infty y^{1-2s}|\partial_\nu U(z,y)|^2\,dy
 =c_s\int_0^\infty t^s|\partial_\nu(-\Delta|_\Omega+t)^{-1}u(z)|^2\,dt
 =\mathcal B_s[u](z)
\end{equation}
for almost every $z\in\partial\Omega$, with equality in $L^1(\partial\Omega)$.
The normal derivative on the left is in the $x$ variables.
\end{proposition}

\begin{proof}
If $\lambda\ne\mu$, from \eqref{eq:profile} we get
\[
 \bigl[y^{1-2s}(\psi_\lambda'\psi_\mu-\psi_\mu'\psi_\lambda)\bigr]'
 =(\lambda-\mu)y^{1-2s}\psi_\lambda\psi_\mu,
\]
that, jointly with the boundary values given also in \eqref{eq:profile}, produces
\begin{equation}\label{eq:profile-product}
 \kappa_s\int_0^\infty y^{1-2s}\psi_\lambda\psi_\mu\,dy
 =\frac{\lambda^s-\mu^s}{\lambda-\mu}
 =c_s\int_0^\infty\frac{t^s}{(\lambda+t)(\mu+t)}\,dt.
\end{equation}
In case of $\lambda=\mu$, dominated convergence in \eqref{eq:profile-product}
gives $s\lambda^{s-1}$. Thus, given $u_m=\sum_{j\le m}u_j\varphi_j$, we get 
\[
 \kappa_s\int_0^\infty y^{1-2s}|\partial_\nu E_s[u_m](z,y)|^2\,dy
=\sum_{j,k\le m}u_ju_k\partial_\nu\varphi_j(z)
\partial_\nu\varphi_k(z)P^{(s)}_{jk}=c_s\int_0^\infty t^s|\partial_\nu R(t)u_m(z)|^2\,dt,
\]
for almost every $z\in\partial\Omega$, where $P^{(s)}_{jk}$ is the divided difference in
\eqref{eq:profile-product}, with its diagonal value as above. The former calculation proves \eqref{eq:flux-equality}
for finite sums of eigenfunctions. For an arbitrary
$u\in D(\lap{\Omega}^{\frac{r}{2}})$, we use its partial sums
$u_m=\sum_{j\le m}u_j\varphi_j$ and prove that the two integrals in \eqref{eq:flux-equality},
evaluated at $u_m$, converge in $L^1(\partial\Omega)$
to the corresponding integrals for $u$.
To this end, take $q=3/2+\delta$ with
$0<\delta<\min\{r-s-1/2,1/2\}$. The trace theorem gives
\[
 \|\partial_\nu U(\cdot,y)\|_2^2
 \le C\|\lap{\Omega}^{\frac{q}{2}}U(\cdot,y)\|_2^2
 \le C\sup_{\lambda\ge\lambda_1}
       [\lambda^{q-r}\psi_\lambda(y)^2]\,\|\lap{\Omega}^{\frac{r}{2}}u\|_2^2.
\]
Since $z^sK_s(z)=O(1)$ at zero and
$K_s(z)=O(z^{-1/2}e^{-z})$ at infinity, we get 
\begin{equation}\label{eq:extension-trace}
 y^{1-2s}\|\partial_\nu U(\cdot,y)\|_2^2
 \le C\|\lap{\Omega}^{\frac{r}{2}}u\|_2^2\times
 \begin{cases}
 y^{2r-2s-2-2\delta}&\quad 0<y\le1,\\
 e^{-cy}&\quad y\ge1.
 \end{cases}
\end{equation}
Since $2r-2s-2-2\delta>-1$, we have
\[
 \int_0^1 y^{2r-2s-2-2\delta}\,dy
 +\int_1^\infty e^{-cy}\,dy<\infty.
\]
Thus, integrating \eqref{eq:extension-trace} with respect to $y$, we get
\begin{equation}\label{eq:lasty}
 \int_0^\infty y^{1-2s}
 \|\partial_\nu E_s[u](\cdot,y)\|_{L^2(\partial\Omega)}^2\,dy
 \le C\|\lap{\Omega}^{\frac{r}{2}}u\|_{L^2(\Omega)}^2.
\end{equation}
For the partial sums $u_m=\sum_{j\le m}u_j\varphi_j$,
the hypothesis $u\in D(\lap{\Omega}^{\frac{r}{2}})$ gives
\[
 \|\lap{\Omega}^{\frac{r}{2}}(u_m-u)\|_{L^2(\Omega)}^2
 =\sum_{j>m}\lambda_j^r|u_j|^2
 \longrightarrow0.
\]
By linearity of the $s$-harmonic extension, applying \eqref{eq:lasty} to $u_m-u$ we get
\[
 \int_0^\infty y^{1-2s}
 \|\partial_\nu E_s[u_m](\cdot,y)
   -\partial_\nu E_s[u](\cdot,y)\|_{L^2(\partial\Omega)}^2\,dy\le
 C\|\lap{\Omega}^{r/2}(u_m-u)\|_{L^2(\Omega)}^2
\to 0.
\]
By Cauchy--Schwarz on $\partial\Omega$ and then in $y$ and the estimate obtained by integrating
\eqref{eq:extension-trace}, we have
\begin{align*}
\Bigl\|\int_0^\infty &y^{1-2s}
 \Bigl(|\partial_\nu E_s[u_m]|^2
       -|\partial_\nu E_s[u]|^2\bigr)\,dy
 \Bigr\|_{L^1(\partial\Omega)}
\\
&\quad\le
 \int_0^\infty y^{1-2s}
 \bigl(
 \|\partial_\nu E_s[u_m](\cdot,y)\|_{L^2(\partial\Omega)}
 +\|\partial_\nu E_s[u](\cdot,y)\|_{L^2(\partial\Omega)}
 \bigr)
 \|\partial_\nu E_s[u_m-u](\cdot,y)\|_{L^2(\partial\Omega)}
 \,dy
\\
&\quad\le
 C\Bigl(
 \|\lap{\Omega}^{\frac{r}{2}}u_m\|_{L^2(\Omega)}
 +\|\lap{\Omega}^{\frac{r}{2}}u\|_{L^2(\Omega)}
 \bigr)
 \|\lap{\Omega}^{\frac{r}{2}}(u_m-u)\|_{L^2(\Omega)}
 \to 0.
\end{align*}
For the resolvent, Lemma~\ref{lem:trace} gives
\[
 \int_0^\infty t^s
 \|\partial_\nu R(t)(u_m-u)\|_{L^2(\partial\Omega)}^2\,dt
 \le C\|\lap{\Omega}^{\frac{r}{2}}(u_m-u)\|_{L^2(\Omega)}^2
 \to 0.
\]
Similarly we also get
\[
 \left\|\int_0^\infty t^s
 \bigl(|\partial_\nu R(t)u_m|^2
       -|\partial_\nu R(t)u|^2\bigr)\,dt
 \right\|_{L^1(\partial\Omega)}
 \to 0.
\]
The two integrals in \eqref{eq:flux-equality}, multiplied
respectively by $\kappa_s$ and $c_s$, are thus equal for every
$u_m$. Since both converge in $L^1(\partial\Omega)$ to
the corresponding expressions for $u$, their limits are
equal in this space. Thus \eqref{eq:flux-equality} holds
for almost every $z\in\partial\Omega$.

\end{proof}
We conclude by applying \eqref{eq:extension-pohozaev-known} 
to the bounded weak solutions of
Theorem~\ref{thm:pohozaev}. Choose $q,r$ as in \eqref{eq:dual-exponents} and set 
$g_m=\lap{\Omega}^su_m$ and $U_m= E_s[u_m]$. Applying \eqref{eq:stress-dilation} to $U_m$ and integrating
over $\Omega\times(\varepsilon,R)$, then letting
$\varepsilon\downarrow0$ and $R\to\infty$, gives
\begin{equation}\label{eq:extension-pohozaev-finite}
 -\frac{N-2s}{2}\langle u_m,\lap{\Omega}^su_m\rangle
 =\int_\Omega g_m(x\cdot\nabla u_m)\,dx
 +\frac{\kappa_s}{2}
 \int_{\partial\Omega}\int_0^\infty
 y^{1-2s}(x\cdot\nu)|\partial_\nu U_m|^2\,dy\,d\sigma.
\end{equation}
For these finite sums, the integrations by parts are justified
by the $H^2$ regularity of the eigenfunctions, and the limits
in $y$ follow from the scalar extension profiles.
The boundary condition at $y=0$ is
\[
 -\kappa_s\lim_{y\downarrow0}y^{1-2s}\partial_yU_m=g_m,
\]
and no equation for $u_m$ is required. As above, we also have
\[
 \langle u_m,\lap{\Omega}^su_m\rangle
 \to\int_\Omega uf(u)\,dx
 \qquad\text{and}\qquad
 \int_\Omega g_m(x\cdot\nabla u_m)\,dx
\to-N\int_\Omega F(u)\,dx.
\]
Moreover, the $L^1(\partial\Omega)$ convergence established
in the proof of Proposition~\ref{prop:flux-equality}, also gives
\[
 \int_{\partial\Omega}\int_0^\infty
 y^{1-2s}(x\cdot\nu)|\partial_\nu U_m|^2\,dy\,d\sigma\\
\to
 \int_{\partial\Omega}\int_0^\infty
 y^{1-2s}(x\cdot\nu)|\partial_\nu U|^2\,dy\,d\sigma.
\]
Passing to the limit in \eqref{eq:extension-pohozaev-finite}
we conclude  \eqref{eq:extension-pohozaev-known}.
Using \eqref{eq:flux-equality} gives \eqref{eq:pohozaev}.

\section*{Fundings}
\noindent A. Ortega is partially funded by the Vicerrectorado de Investigación, Transferencia y Divulgación Científica of the Universidad Nacional de Educación a Distancia under the Plan de Promoción de Investigación through the research project \textit{Proyectos Investigación Tipo A. EDP no locales con dato de frontera mixto Dirichlet-Neumann}, Ref. 2026/00131/001.

%\section*{Authors contribution}
%\noindent CRediT: \textbf{Alejandro Ortega}: Conceptualization, Formal analysis, Investigation, Writing -- original draft,
%Writing -- review \& editing.
%
%\section*{ORCID}
%\noindent \author{Alejandro Ortega\,\orcidlink{0000-0003-1902-4275} \url{https://orcid.org/0000-0003-1902-4275}}
%
%\section*{Disclosure statement}
%\noindent No potential conﬂict of interest was reported by the author.

\section*{AI usage disclosure}
\noindent The author used OpenAI, GPT-6.2 to assist with internal consistency; 
suggesting ways of avoiding repetition and simplifying the presentation. 
All content was verified by the author.
%The authors are responsible for 
%independently verifying all mathematical arguments and results and bear sole responsibility for the content of the article,
%its conclusions, and any remaining errors.

%\section*{Data availability statement}
%\noindent No dataset has been analyzed or generated in connection with this work.

%\section*{Declarations}
%Consent to Publish, Consent to Participate, and Ethics declarations: not applicable
%Data Availability declaration: Not applicable.
%Authors’ contributions: 

\end{document}